%% file: main.tex
\documentclass[10pt,letterpaper,twocolumn]{article}
\usepackage[hmargin=0.76in,vmargin=0.75in,columnsep=0.26in,footskip=0.4in]{geometry}
\usepackage[T1]{fontenc}
\usepackage{amsmath,amssymb,amsthm}
\usepackage{newtxtext,newtxmath,microtype}
\usepackage[authoryear,round]{natbib}
\usepackage{titlesec}
\usepackage{booktabs,mathtools,needspace,enumitem,tikz}
\usetikzlibrary{shapes.geometric}
\usepackage[font=small,labelfont=bf,labelsep=period]{caption}
\usepackage{algorithm,algpseudocode}

\definecolor{link}{HTML}{174969}
\usepackage[hidelinks,
  pdftitle={Adaptive Gradient Descent Breaks the Silver Rate},
  pdfauthor={Maxim Divilkovskiy}]{hyperref}
\titleformat{\section}{\large\bfseries\raggedright}{\thesection.}{0.5em}{}
\titlespacing*{\section}{0pt}{10pt}{5pt}
\title{Adaptive Gradient Descent Breaks the Silver Rate}
\author{Maxim Divilkovskiy\\[2pt]
  \small\href{mailto:divilkovskii.mm@phystech.edu}{\texttt{divilkovskii.mm@phystech.edu}}}
\date{}
\newcommand{\repositoryURL}{https://github.com/sizzziy/adaptive-gd-break-silver}

\makeatletter
\newcommand{\draftAuthor}{\@author}
\newcommand{\draftTitle}{\@title}
\makeatother
\newtheorem{theorem}{Theorem}
\newtheorem{proposition}{Proposition}
\newtheorem{corollary}{Corollary}
\newtheorem{lemma}{Lemma}[section]
\theoremstyle{definition}
\newtheorem{definition}{Definition}
\newcommand{\pl}{\mathcal P}
\newcommand{\un}{\mathrm{ord}}
\newcommand{\R}{\mathbb R}
\newcommand{\E}{\mathbb E}

\newcommand{\grouphead}[1]{\par\needspace{3\baselineskip}\smallskip\noindent\textbf{#1}\enspace}

\titleformat{\subsection}{\normalsize\bfseries\raggedright}{\thesubsection.}{0.45em}{}
\titlespacing*{\subsection}{0pt}{8pt}{4pt}
\setlist{leftmargin=1.6em,itemsep=2pt,topsep=4pt}
\newcommand{\gap}{f(x_T)-f^\star}

\newcommand{\proofin}[1]{\par\nobreak\noindent\textit{Proof.} See \hyperref[#1]{Appendix~\ref*{#1}}.\par\smallskip}
\begin{document}
\twocolumn[%
\begin{@twocolumnfalse}
{\centering
{\LARGE\bfseries \draftTitle\par}\vspace{9pt}
{\large\begin{tabular}{c}\draftAuthor\end{tabular}\par}}
\begin{abstract}
\noindent\input{abstract}
\end{abstract}
{\centering\small
The reference implementations, finite checks and Lean formalization are available at\\[2pt]
\expandafter\url\expandafter{\repositoryURL}\par}
\vspace{0.5em}
\end{@twocolumnfalse}]
\input{introduction}
\clearpage
\input{model}
\clearpage
\input{elementary}
\input{composition}
\newpage
\input{randomization}
\clearpage
\input{extensions}
\input{conclusion}
\onecolumn

\input{references}
\clearpage
\appendix
\numberwithin{equation}{section}
\allowdisplaybreaks[1]
\setlength{\parskip}{1.5pt}
\setlength{\parindent}{0pt}
\input{proofs/basics}

\input{proofs/elementary}
\input{proofs/recursion}

\input{proofs/horizon}
\input{proofs/randomization}
\input{proofs/radius}
\input{proofs/values}
\end{document}

%% file: abstract.tex
Determining the optimal convergence rate of adaptive gradient descent is a fundamental problem in first-order optimization. For smooth convex minimization, the Silver Stepsize Schedule attains the optimal worst-case rate $\Theta(T^{-s})$ among deterministic schedules fixed in advance, where $s=\log_2(1+\sqrt{2})\approx 1.2716$. We construct a deterministic adaptive stepsize policy that achieves a last-iterate objective error of $O(T^{-51/40})$ uniformly over all dimensions and horizons, using one first-order oracle evaluation per iteration. Since $51/40=1.275>s$, this establishes a polynomial separation in worst-case oracle complexity between adaptive and predetermined deterministic gradient descent. Our recursive composition framework also yields a randomized schedule that is sampled before optimization begins and attains the same exponent in expectation for every fixed objective. We further improve the dependence on the condition number for strongly convex minimization and quantify the acceleration achievable with a limited number of function-value evaluations.

%% file: introduction.tex
\section{Introduction}\label{sec:introduction}

Gradient descent is one of the most fundamental algorithms in optimization. For a convex function $f$ with $L$-Lipschitz continuous gradient, it generates a sequence of iterates according to
\begin{equation}\label{eq:gd}
  x_{t+1}=x_t-\frac{h_t}{L}\nabla f(x_t).
\end{equation}
The classical choice $h_t=1$ achieves a worst-case objective error of $O(1/T)$~\citep{dt}. While accelerated methods attain the rate $O(1/T^2)$ through extrapolation~\citep{nesterov83}, determining the extent to which gradient descent can be accelerated through stepsize selection alone has remained a fundamental problem.

\citet{grimmer23} showed that periodic long steps improve the constant in the classical bound. \citet{gswlong} obtained a polynomial improvement for the best iterate under a bounded sublevel set assumption. \citet{ap1,ap2} introduced the recursively constructed Silver Stepsize Schedule, achieving
\[
  f(x_T)-f^\star=O(T^{-s}),\qquad
  s=\log_2(1+\sqrt{2})\approx1.2716.
\]
They conjectured that this exponent is optimal among predetermined stepsize schedules. \citet{gswgap} obtained the same exponent for the objective gap and the squared gradient norm using two different schedules.

Lower bounds~\citep{mc,jcy,yl} culminated in the sharp result of \citet{jh}, establishing the optimality of the silver rate up to constant factors, even for arbitrary real predetermined stepsizes. 

Adaptive stepsize selection, however, is central to modern optimization. Methods such as AdaGrad~\citep{duchi11} and Adam~\citep{adam} adapt the geometry of the updates, while the methods of \citet{bb} and \citet{mm} preserve the gradient direction and adjust the scalar stepsize using past observations. The lower bounds for deterministic predetermined schedules leave open whether such scalar feedback can improve the silver exponent.

\medskip
\noindent\textbf{Our contributions.}
We establish that adaptivity strictly improves this exponent. Given a horizon $T$, a smoothness bound $L$ and a bound $R$ on the initial distance to a minimizer, we construct a deterministic adaptive gradient descent method with nonnegative scalar stepsizes satisfying
\begin{equation}\label{eq:main-rate}
  f(x_T)-f^\star\leq\frac{2LR^2}{9T^{51/40}}.
\end{equation}
The guarantee holds uniformly over all dimensions and iteration horizons, using a single first-order oracle evaluation per iteration. Since $51/40>\log_2(1+\sqrt{2})$, this establishes a polynomial separation in worst-case oracle complexity between adaptive and predetermined gradient descent in the deterministic setting.

Randomization alone also suffices. We construct a distribution over predetermined stepsize schedules attaining the same guarantee in expectation for every independently fixed objective, addressing a question raised by \citet[Section~6]{apr}. These results establish a fundamental distinction in oracle complexity between selecting a single deterministic schedule in advance and allowing either feedback or randomization.

We also improve the bounds for strongly convex objectives and quantify how the convergence exponent depends on the number of function values observed. Both the deterministic and randomized guarantees follow from a recursive composition principle that builds on earlier work~\citep{gsw,zj} and exploits cancellation between the performance bounds of alternative continuations of a common trajectory.

\medskip
\noindent\textbf{Paper organization.}
Section~\ref{sec:model} formulates the oracle model and states the main results. Section~\ref{sec:elementary} establishes a strict improvement over the silver exponent by perturbing the Silver Stepsize Schedule. Section~\ref{sec:composition} develops the recursive construction attaining exponent $51/40$. Section~\ref{sec:randomization} presents the randomized construction. Section~\ref{sec:extensions} treats unknown initial distance, strongly convex objectives, and limited access to function values. Section~\ref{sec:conclusion} concludes the paper. The appendices contain all proofs.

%% file: model.tex
\section{Problem formulation and main results}\label{sec:model}

\subsection{First-order oracle model}
We consider the unconstrained minimization of a differentiable convex function $f\colon\R^d\to\R$ satisfying
\[
 \|\nabla f(x)-\nabla f(y)\|\le L\|x-y\|
 \quad\text{for all }x,y\in\R^d.
\]
We assume that a minimizer $x^\star$ exists and that $\|x_0-x^\star\|\le R$. Here $\|\cdot\|$ denotes the Euclidean norm and $f^\star=f(x^\star)$.

The input consists of the dimension $d$, the initial point $x_0$, the bounds $L,R>0$, and an integer horizon $T\ge1$. Neither $x^\star$ nor $f^\star$ is available to the algorithm. At iteration $i=0,\ldots,T-1$, a first-order oracle returns $f_i=f(x_i)$ and $g_i=\nabla f(x_i)$. The next iterate is given by~\eqref{eq:gd}, with a finite normalized stepsize $h_i\ge0$. Oracle evaluations are restricted to the current iterate. We assume exact arithmetic and measure performance at the last iterate $x_T$.

\begin{definition}[Stepsize selection]\label{def:policies}
We consider three classes of stepsize policies.
\begin{enumerate}[label=(\roman*)]
\item A \emph{deterministic predetermined} schedule fixes all $T$ stepsizes before the first oracle call.
\item A \emph{deterministic adaptive} policy selects $h_i$ as a measurable function of the input parameters and the history $\mathcal H_i=(x_j,f_j,g_j)_{j=0}^i$.
\item A \emph{randomized predetermined} schedule draws all $T$ stepsizes jointly before the first oracle call. The distribution may depend on the input parameters. The instance is fixed independently of the draw.
\end{enumerate}
\end{definition}

All three classes use the same gradient update. In particular, an adaptive policy may use the entire history to determine the length of a step, while the current gradient determines its direction.

\subsection{Deterministic predetermined schedules}
We measure the normalized objective error by
\[
  \frac{f(x_T)-f^\star}{LR^2}.
\]
A worst-case guarantee holds uniformly over all dimensions, admissible functions and initial points. For randomized schedules, we take the expectation for each fixed instance before taking the worst case.

\begin{proposition}[Silver rate~\citep{ap2,jh}]\label{prop:silver}
Let $s=\log_2(1+\sqrt2)$. The Silver Stepsize Schedule achieves worst-case normalized error $O(T^{-s})$. For every deterministic predetermined schedule, there exists an admissible instance with normalized error at least $cT^{-s}$ for an absolute constant $c>0$, even if the stepsizes may be negative.
\end{proposition}
\proofin{app:benchmark}

The dimension of the instance in the lower bound may depend on $T$. The bound also applies when the schedule depends on the dimension and the initial point.

\subsection{Adaptive and randomized convergence rates}
Throughout the remainder of the paper, let $p=51/40$.

\begin{theorem}[Deterministic adaptive stepsizes]\label{th:sharp}
For every $T\ge1$, there exists a deterministic adaptive policy such that
\[
 f(x_T)-f^\star\le\frac{2LR^2}{9T^p}.
\]
For fixed $T,L,R$, each stepsize $h_i$ depends on the oracle history only through $(f_j,\|g_j\|^2)_{j=0}^i$.
\end{theorem}
\proofin{app:horizon}

\begin{theorem}[Randomized predetermined stepsizes]\label{th:random}
For every $T\ge1$, there exists a distribution on $[0,\infty)^T$ depending only on $T$ such that, for every admissible instance,
\[
 \E[f(x_T)-f^\star]\le\frac{2L\|x_0-x^\star\|^2}{9T^p}.
\]
The resulting algorithm requires only gradient evaluations and the smoothness bound $L$.
\end{theorem}
\proofin{app:randomization}

Since $p>s$, both Theorems~\ref{th:sharp} and~\ref{th:random} improve the optimal deterministic predetermined exponent. To attain normalized error at most $\varepsilon$, the two constructions require $O(\varepsilon^{-40/51})$ oracle calls, whereas the optimal deterministic predetermined complexity is $\Theta(\varepsilon^{-1/s})$. The difference between the complexity exponents is $1/s-40/51\approx0.002126$. This comparison concerns the asymptotic dependence on $\varepsilon$.

\begin{table}[hbt]
\centering\small
\caption{Oracle complexity for normalized objective error $\varepsilon$ and, under strong convexity, relative squared distance $\varepsilon$. The last column omits a common factor $\log(1/\varepsilon)$ and assumes $\kappa=L/\mu\ge2$ and $0<\varepsilon\le1/2$. Randomized guarantees hold in expectation.}\label{tab:complexity}
\setlength{\tabcolsep}{3pt}
\begin{tabular}{@{}lcc@{}}
\toprule
Stepsize policy & Convex & Strongly convex\\
\midrule
Unit steps & $O(\varepsilon^{-1})$ & $O(\kappa)$\\
Deterministic, predetermined & $\Theta(\varepsilon^{-1/s})$ & $\Theta(\kappa^{1/s})$\\
Deterministic, adaptive & $O(\varepsilon^{-40/51})$ & $O(\kappa^{40/51})$\\
Randomized, predetermined & $O(\varepsilon^{-40/51})$ & $O(\kappa^{40/51})$\\
\bottomrule
\end{tabular}
\end{table}

Table~\ref{tab:complexity} summarizes the comparison for smooth convex and strongly convex objectives. Section~\ref{sec:extensions} gives the corresponding restart guarantees.

%% file: elementary.tex
\section{Adaptive perturbation of the Silver Stepsize Schedule}\label{sec:elementary}

In this section we construct an adaptive perturbation of the Silver Stepsize Schedule that strictly improves its convergence exponent. At each level of the recursion, we shorten a block of steps and use the observed trajectory to determine whether to restore the omitted part. Both continuations preserve the prescribed sum of stepsizes, although they may require different numbers of oracle calls.

\begin{proposition}[Elementary separation]\label{prop:elementary}
A deterministic adaptive rule using only $T,L,R$ and the observed values and squared gradient norms satisfies
\[
 \gap\le LR^2(10/T)^{s+10^{-4}}.
\]
\end{proposition}
\proofin{app:elementary}
The construction requires a single perturbation parameter. Section~\ref{sec:composition} extends the argument to obtain the larger exponent $51/40$.

\subsection{Block length and objective error}
Use normalized coordinates $(x-x_0)/R$ and function values $f/(LR^2)$ so that $L=R=1$. Write $G_i=\|g_i\|^2$. A block from $k$ through $e$ contains $n=e-k+1$ observations and $n-1$ internal updates. For a fixed schedule, the final endpoint can enter the analysis without an oracle call. Thus $T$ steps can account for $T+1$ points. We call
\[
 M=1+\sum_{i=k}^{e-1}h_i
\]
its \emph{mass}. The additional unit accounts for a unit step used only in the analysis. Joining blocks of masses $M_1,M_2$ with a step of size $1+u$ produces a block of mass $M_1+M_2+u$. The connector uses the gradient at the preceding endpoint, so the two observation counts add.

The following signed quantity is available at the last observation of the block.
\begin{equation}\label{eq:credit}
\begin{split}
 C={}&\sum_{i=k}^{e-1}h_i\big[2(f_i-f_e)+(1-h_i)G_i\big]\\
 &{}-M(M-1)G_e .
\end{split}
\end{equation}
Only one running sum in addition to the accumulated stepsizes is needed to evaluate~\eqref{eq:credit}. For a block beginning at $x_0$, smooth convex interpolation gives
\begin{equation}\label{eq:root-main}
 C+2M(f_e-f^\star)\le1 .
\end{equation}
Thus a large mass gives a small final error provided the signed quantity is bounded below. A positive $C$ also permits a larger observation count. For a price $\tau>0$, our recursive estimate takes the form
\begin{equation}\label{eq:one-bound}
 \tau n\le K\tau M^\nu+C .
\end{equation}
Here $0<\nu<1$ controls the growth of the number of observations with mass. For $T\ge 2K$, taking $\tau=2/T$ and $K M^\nu=T/2$ gives the joint bound $n/T+M(f_e-f^\star)\le1$. This explains why reducing $\nu$ increases the convergence exponent.

\subsection{Perturbation of the equal split}
For $0<x<1$ put $a(x)=(1-x)/(1+x)$. A split into masses $a(x)M$ and $xM$, connected by a step $1+xa(x)M$, satisfies
\[
 C\ge C_{\rm left}+x^{-2}C_{\rm right}.
\]
The equal split uses $\sigma=\sqrt2-1$, the fixed point of $a$. Its two children have total relative cost $2\sigma^\nu$. This is one at $\nu_0=1/s$.

For $0<\delta<1/6$, split the left child once more and shorten its second child by $\delta\sigma M$, keeping the connector between the first two children unchanged. The resulting prefix has mass $\sigma(1-\delta)M$. Denote its signed quantity by $C_P$ and those of its children by $C_1,C_2$. The decision depends on the discrepancy
\[
 H=C_1+\sigma^{-2}C_2-C_P .
\]
This is a comparison of three quantities from the same trajectory. Neither of the possible continuations has been queried.

\begin{figure}[tb]
\centering
\begin{tikzpicture}[x=1cm,y=1cm, every node/.style={font=\small},
 block/.style={draw=link!70,fill=link!5,rounded corners=1.5pt,inner sep=3pt,minimum height=6mm},
 edge/.style={->,>=stealth,semithick,draw=link}]
\node[block] (a) at (0,0) {$\sigma^2$};
\node[block] (b) at (1.7,0) {$\sigma(\sigma-\delta)$};
\node[diamond,draw=link,fill=white,inner sep=1.5pt] (h) at (3.45,0) {$H$};
\node[block] (x) at (6.6,0.52) {$X$};
\node[block] (f) at (5.35,-0.52) {$\sigma\delta$};
\node[block] (r) at (6.6,-0.52) {$\sigma$};
\draw[edge] (a)--(b);
\draw[edge] (b)--(h);
\draw[edge] (h.east)--(4.5,0.52)--node[above]{skip}(x);
\draw[edge] (h.east)--(4.5,-0.52)--(f);
\node[below] at (4.38,-0.53) {fill};
\draw[edge] (f)--(r);
\end{tikzpicture}
\caption{Relative masses in the perturbed silver recursion. The same two children precede both continuations. The diamond marks the decision based on $H$.}\label{fig:cut}
\end{figure}
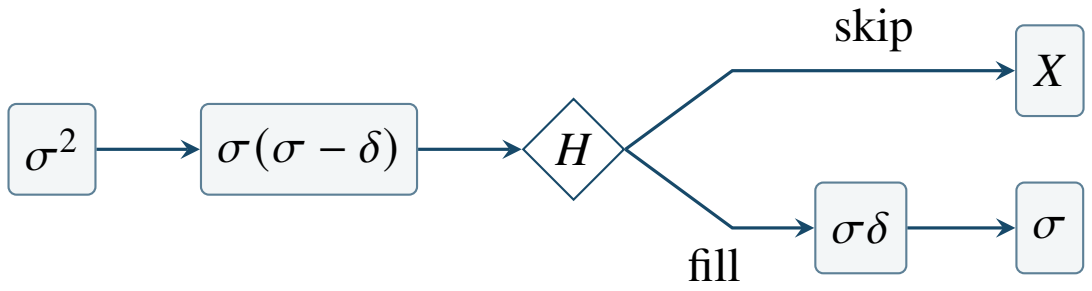

\subsection{Selection of the continuation}
On the \emph{skip} branch the method joins the prefix directly to a block of relative mass $X=a(\sigma(1-\delta))$. On the \emph{fill} branch it restores the omitted mass with a child of relative mass $\sigma\delta$ and uses the original right child of relative mass $\sigma$. Figure~\ref{fig:cut} shows the two choices.

Write $W_j$ for the sum of the relative child masses raised to $\nu$ on branch $j$, including the two common children. Branches $0$ and $1$ denote skip and fill, respectively. Define
\[
 \gamma=\frac{(\sigma^{-2}-1)\delta(1-\delta-\sigma)}
 {(1-\delta)^2}.
\]
The quantity controlling the observation count on branch $j$ is
\begin{equation}\label{eq:skip-score}
 K\tau M^\nu W_j+(1-j/\gamma)H .
\end{equation}
The algorithm chooses the smaller score and skips on a tie. In particular, filling is preferable exactly when
\[
 H>\gamma K\tau M^\nu(W_1-W_0).
\]
Thus $H/\gamma$ must exceed the additional cost $K\tau M^\nu(W_1-W_0)$ of filling.

The weighted average of the two scores with weights $1-\gamma,\gamma$ is independent of $H$. Its relative cost is
\[
\begin{aligned}
 W(\delta,\nu)={}&\sigma^{2\nu}+[\sigma(\sigma-\delta)]^\nu+X^\nu\\
 &+\gamma[(\sigma\delta)^\nu+\sigma^\nu-X^\nu].
\end{aligned}
\]
The essential feature of the perturbation is that the weight of the fill branch is of order $\delta$. Its extra block therefore contributes only $O(\delta^{1+\nu})$ to the average. At the silver exponent the first-order change in the other terms is strictly negative:
\[
 W(0,\nu_0)=1,\qquad
 \partial_{\delta+} W(0,\nu_0)=-\nu_0\sigma/4 .
\]
This leaves room to decrease $\nu$ below $\nu_0$. With $\delta=1/100$, the choice $\nu=(s+10^{-4})^{-1}$ and $K=5$ suffices. The exact child prices, base case and proof of~\eqref{eq:one-bound} appear in Appendix~\ref{app:elementary}.

%% file: composition.tex
\section{Recursive construction with exponent 51/40}\label{sec:composition}

In this section we construct an adaptive policy with convergence exponent $51/40$. The composition inequality of Section~\ref{sec:elementary} can be written as an identity by retaining a nonnegative term that compares the endpoints of the two children. We use this term in the recursive analysis of the right child.

\begin{theorem}[Convergence with a fixed observation price]\label{th:main}
For every $T\ge1$ a deterministic adaptive policy using $L,R,T$ satisfies
\[
 \gap\le LR^2(5/T)^p .
\]
\end{theorem}
\proofin{app:recursion}
Theorem~\ref{th:main} establishes the exponent with a fixed price per observation. Algorithm~\ref{alg:horizon} in Appendix~\ref{sec:execution} attains the coefficient in Theorem~\ref{th:sharp} by controlling the observation count across all recursive calls.

\subsection{Comparisons with earlier observations}
Continue in normalized units. Let $t_i=1+\sum_{j<i}h_j$ and $p_i=f_i-G_i/2$. For each observation store the coefficients of the polynomial
\begin{equation}\label{eq:poly}
\begin{split}
 \pl_i(u,v)={}&2f_i+\sum_{j<i}h_j[2f_j+(1-h_j)G_j]\\
 &+(u+v-2t_i)p_i-(u-t_i)(v-t_i)G_i .
\end{split}
\end{equation}
The running sum is common to all active blocks. Evaluating a stored polynomial at a future time requires only the two time arguments. In particular, if a block starts at observation $k$ with prescribed mass $M$, its final time $t_e=t_k+M-1$ is known at entry even though its final index $e$ depends on later choices.

For $i<j$ with $h_i\ge1$, the comparison
\[
 R_{ij}=(\pl_i-\pl_j)(t_i,t_j)
\]
is nonnegative by Lemma~\ref{lem:R}. It remains valid for arbitrary intervening steps. This allows a child to use a comparison with an observation outside its own trajectory.

The signed quantity $D_{\un}=C$ of an \emph{ordinary block} uses only observations within the block. An \emph{anchored block} also uses an earlier observation $o<k$ with $h_o\ge1$ and a parameter $a\in(0,1)$ such that
\[
 \frac{t_e-t_o}{M}=\frac2{1+a}.
\]
It uses the augmented quantity
\[
 D_a=C+(1-a^2)R_{oe}.
\]
For an ordinary block split into a left child of relative mass $b=(1-a)/(1+a)$ and a right child of relative mass $a$, we have the exact identity
\begin{equation}\label{eq:enter-main}
 C=C_{\rm left}+a^{-2}D_{a,{\rm right}}.
\end{equation}
Here the right child's anchor is the last observation of the left child. Dropping $R_{oe}$ recovers the inequality of Section~\ref{sec:elementary}. Keeping it changes how much work is required of the right child.

\subsection{Branch inequalities for anchored blocks}
Consider an anchored block. First execute two ordinary children. Denote their final observations by $i_1,i_2$. The remaining mass can be completed in either of two ways:
\begin{itemize}
\item Path A uses four successive anchored children. Each uses the preceding endpoint as its anchor.
\item Path B uses one child. Its comparison can reach back across the second common child to $i_1$.
\end{itemize}
The type and mass determine all child masses and connectors. Figure~\ref{fig:anchors} in Appendix~\ref{sec:branches} shows the anchors on each path.

For each anchor parameter $a$, fix $V>1$ as in Appendix~\ref{sec:work} and define
\[
 k'=(V+1)/2,\qquad
 g=\frac{1-a}{k'-a},\qquad h=1-g .
\]
The unindexed $g,h$ denote scalar weights. To specify the observable quantity, use $P_i(u,v)=\pl_i(t_e-Mu,t_e-Mv)$ and $x=2/(1+a)$. Define
\begin{equation}\label{eq:H-main}
\begin{split}
 H={}&(1-a^2)(P_o-P_{i_2})(x,0)\\
 &+\frac gh(V^2-1)(P_{i_2}-P_{i_1})(1/k',0).
\end{split}
\end{equation}
The argument zero corresponds to the prescribed final time. Computing $H$ requires no observation at $e$.

For $I\in\{A,B\}$, the composition bound has the form
\begin{equation}\label{eq:path-main}
 D_a\ge C_1+V^2C_2+\eta_I+
             \sum_{j\in I}\lambda_{Ij}D_j ,
\end{equation}
where $j$ ranges over the children after the common prefix. The coefficients $\lambda_{Ij}$ are positive, and
\[
 \eta_A=-\frac hg H,\qquad \eta_B=H .
\]
The two alternatives differ in the coefficient of a single observable quantity. The exact geometric choices that give~\eqref{eq:path-main} are in Lemma~\ref{lem:two}.

\subsection{Observation bounds and adaptive selection}
A block of mass $M$ and type $a$ satisfies
\begin{equation}\label{eq:allowance}
 n\le K F_a M^{1/p}+D_a/\tau .
\end{equation}
Here $n$ counts observations, $K$ is common to all blocks, and $F_a$ describes the dependence of the bound on the anchor. We normalize $F_{\un}=1$ for ordinary blocks. The price $\tau>0$ converts the signed quantity into units of observations. A child with coefficient $\lambda$ in~\eqref{eq:path-main} receives price $\tau/\lambda$.

For a continuation $I\in\{A,B\}$, let $\mathcal J_I$ include both common children and all children specific to $I$. If child $j$ has mass $M_j$ and type $a_j$, use the bounds $W_I$ computed from the rounded entries of Appendix~\ref{sec:work}, so that
\[
 \sum_{j\in\mathcal J_I} F_{a_j}(M_j/M)^{1/p}\le W_I .
\]
Their weighted mean satisfies
\begin{equation}\label{eq:weighted-cost}
 gW_A+hW_B\le F_a .
\end{equation}
For example, at $a=5/12$ we have $W_A\approx0.992861$ and $W_B\approx0.999526$. Although $W_B>F_a=0.99625$, the weighted mean is less than $0.996241$.

To account for the observed prefix, assign each continuation the score
\[
 S_I=KM^{1/p}(F_a-W_I)+\eta_I/\tau .
\]
The first term measures the difference between the parent and child observation bounds. The second incorporates the measured discrepancy $H$. Since $g\eta_A+h\eta_B=0$, the weighted mean of the scores is nonnegative under~\eqref{eq:weighted-cost}. The policy selects the larger score. Equivalently, it selects A precisely when
\[
 H\le g\tau KM^{1/p}(W_B-W_A).
\]
Thus a single scalar comparison determines whether to use four additional children or one.

\begin{algorithm}[htb]
\caption{Adaptive block of mass $M$ at price $\tau$}\label{alg:fixed}
\small
\begin{algorithmic}[1]
\If{$M<M_0$}
 \State Execute the fixed schedule of Appendix~\ref{sec:proof}.
\ElsIf{the block is ordinary}
 \State Set $b=(1-a_0)/(1+a_0)$.
 \State Run an ordinary child of mass $bM$ at price $\tau$.
 \State Take the connector step $1+a_0bM$.
 \State Run the right child of mass $a_0M$ at price $a_0^2\tau$,
 \Statex \hspace{\algorithmicindent}anchored at the end of the left child.
\Else
 \State Run the common children at prices $\tau,\tau/V^2$.
 \State Evaluate $H$ by~\eqref{eq:H-main} and compute $S_A,S_B$.
 \State Choose A if $S_A\ge S_B$, and B otherwise.
 \State Run the chosen children at prices $\tau/\lambda_{Ij}$.
\EndIf
\end{algorithmic}
\end{algorithm}

Algorithm~\ref{alg:fixed} uses $a_0=5/12$ and $M_0=500$. Insert all connectors as in Appendix~\ref{sec:split}. Appendices~\ref{sec:split}--\ref{sec:proof} specify the child masses, connectors and parameters, and verify~\eqref{eq:weighted-cost} for the four possible anchor parameters. For $T\ge5$ the initial block is ordinary, with mass $(T/5)^p$ and price $2/T$. The policy completes the horizon with zero steps. For $T<5$ it takes zero steps throughout.

%% file: randomization.tex
\section{Randomization of the stepsize schedule}\label{sec:randomization}

In this section we replace the adaptive comparison in Algorithm~\ref{alg:fixed} by random selection. The probabilities $g,h$ depend only on the block type, so the entire sequence can be sampled before observing the objective.

\subsection{Distribution over stepsize sequences}
For $T>20000$, at each anchored block select A with probability $g$ and B with probability $h$ using fresh randomness. The resulting tree determines both the stepsizes and the observation count $n$. We condition on $n\le T$ by rejection sampling. Rejected trees require no oracle calls.

\begin{algorithm}[ht]
\caption{Sampling for Theorem~\ref{th:random}}
\small
\begin{algorithmic}[1]
\If{$T\le20000$}
 \State \Return the $T$ steps of $B_{T+1}$ in~\eqref{eq:fixed}.
\EndIf
\Repeat
 \State Set up the prefixes and final pair of Appendix~\ref{sec:mass}.
 \State Expand each prefix recursively down to $m<10^5$.
 \Statex \hspace{\algorithmicindent}Use the ordinary split at ordinary nodes and draw
 \Statex \hspace{\algorithmicindent}A or B with probabilities $g,h$ at anchored nodes.
 \State Use the fixed leaves of Appendix~\ref{sec:mass}.
 \State Count $n$ observations, including the final pair.
\Until{$n\le T$}
\State \Return the $n-1$ steps padded with zeros to length $T$.
\end{algorithmic}
\end{algorithm}

\subsection{Expected error under a fixed oracle budget}
In a simpler variant for $T\ge5$, randomizing Algorithm~\ref{alg:fixed} with initial mass $(T/5)^p$ gives $\E n\le T/2$ before conditioning. Hence a draw is accepted with probability at least $1/2$. This already gives the exponent $p$ in expectation with the constant of Theorem~\ref{th:main}.

For the guarantee of Theorem~\ref{th:random}, we instead use the initial blocks and terminal construction of Appendix~\ref{app:horizon}, with the same branch probabilities. For $T\le20000$ the final endpoint is used only in the analysis and the schedule is accepted directly. Otherwise its terminal weight $W=1+2\sum_i h_i$ is common to all paths. If $e$ denotes the endpoint before conditioning, Appendix~\ref{app:randomization} gives
\[
 \E[f_e-f^\star]\le\frac{L\|x_0-x^\star\|^2}{2W}.
\]
Conditioning increases this bound by a factor of at most $1/\Pr(n\le T)$. The acceptance probability is estimated separately because conditioning on the total count can change the probabilities of individual branches.

\subsection{Comparison with the deterministic lower bound}
In Proposition~\ref{prop:silver}, the hard instance may depend on the realized schedule. In Theorem~\ref{th:random}, the objective and starting point are fixed independently of the draw. This distinction permits a strict improvement in expectation, addressing the question of \citet[Section~6]{apr} for general convex objectives. The case of independent arcsine stepsizes remains separate.

%% file: extensions.tex
\section{Information constraints and strong convexity}\label{sec:extensions}

In this section we examine the dependence of the adaptive policy on the initial distance bound and on access to function values. We also derive the oracle complexity of the restarted algorithms under strong convexity.

\subsection{Adaptation without an initial distance bound}
In place of $R$, each preliminary block uses its own initial gradient for normalization. All prefixes of the terminal procedure share the scale set by the gradient at the start of that procedure.

\begin{theorem}[Unknown initial distance]\label{th:relative}
For every $T\ge1$ a deterministic adaptive policy given only $T,L$ and the oracle observations satisfies
\[
 \gap\le\frac{0.224\,L\|x_0-x^\star\|^2}{T^p}.
\]
\end{theorem}
\proofin{app:radius}

In units with $L=1$, let $G$ denote the squared norm of the initial gradient of a block of mass $m$. For a fixed scale factor $b>1$ specified in Appendix~\ref{sec:scale}, the modified policy satisfies the following estimate for an ordinary block starting at $X$.
\[
 \|y_e-x^\star\|^2+m^2G_e
 \le \|X-x^\star\|^2+(m/b)^2G,
\]
where $y_e=x_e-g_e$. This estimate identifies the additional term introduced by the choice of scale. The policy first executes ordinary blocks of geometrically increasing mass. Each block controls the gradient term required at the start of the next one. This construction removes the need to estimate the distance to the minimizer.

\subsection{Restart under strong convexity}
Suppose $f$ is also $\mu$-strongly convex with known $\mu>0$. Write $\kappa=L/\mu$. We measure accuracy by squared distance to the minimizer relative to the initial squared distance.

\begin{corollary}[Restarted gradient descent]\label{cor:strong}
For $0<\varepsilon\le1/2$, a deterministic adaptive policy achieves
\[
 \|x_T-x^\star\|^2\le\varepsilon\|x_0-x^\star\|^2
\]
within $\lceil\kappa^{40/51}\rceil\lceil\log_2(1/\varepsilon)\rceil$ steps. A randomized predetermined schedule achieves the same guarantee in expectation within the same horizon.
\end{corollary}
\proofin{app:strong}
\newpage

Each epoch starts at the preceding endpoint. Its length is $\lceil\kappa^{40/51}\rceil$. The deterministic policy of Theorem~\ref{th:relative} contracts squared distance by a factor of at most $0.448$ per epoch. Independent lists from Theorem~\ref{th:random} give a factor of at most $4/9$ in conditional expectation. All lists can be sampled before the first epoch. For $\kappa\ge2$, the optimal exponent of $\kappa$ for deterministic predetermined schedules is $1/s$~\citep{ap1,jh}.

\subsection{Complexity with limited function-value evaluations}
We count gradient evaluations and function-value evaluations separately. At each iterate the policy queries the gradient and may also request the function value. We again assume that $R$ is given.

\begin{theorem}[Value-query budget]\label{th:values}
The guarantee of Theorem~\ref{th:sharp} can be attained with $T$ gradients and at most $\lfloor T/1400\rfloor$ function values. More generally, for each integer $1\le K\le T$ a deterministic adaptive policy using at most $K$ values satisfies
\[
 \gap\le
 \frac{2LR^2}{9\,T^s\min\{T,512K\}^{p-s}} .
\]
\end{theorem}
\proofin{app:values}

Only the final observation of each fixed block is needed to form a conservative estimate of the comparisons used by its parent. The method can therefore increase the number of steps inside such a block without increasing the number of value readings. Appendix~\ref{app:values} shows how to distribute these additional steps using balanced silver splits.

For $K=\lceil T^\beta\rceil$ with $0\le\beta\le1$, the guaranteed exponent is $s+\beta(p-s)$. In particular, $\lceil\sqrt T\rceil$ readings suffice for exponent $(s+p)/2$. Even a budget tending to infinity more slowly than every positive power of $T$ gives $o(T^{-s})$ normalized error.

%% file: conclusion.tex
\section{Conclusion}\label{sec:conclusion}

In this paper, we have shown that the complexity of gradient descent depends fundamentally on how stepsizes are selected. Our recursive composition principle yields a convergence exponent of $51/40$ for deterministic adaptive policies and, in expectation, for randomized schedules chosen in advance. Each construction gives a polynomial improvement in worst-case oracle complexity over the optimal deterministic predetermined schedule. We also obtained improved bounds for strongly convex minimization and showed that a sublinear number of function-value evaluations suffices for deterministic acceleration beyond the silver rate. The optimality of the silver rate is therefore specific to deterministic predetermined schedules and does not extend to adaptive or randomized stepsize selection.

\medskip
\noindent\textbf{Use of generative AI.}
Generative AI models assisted in developing the proofs, checking the mathematical derivations and computations, formalizing the main results in Lean, and revising the manuscript.

%% file: proofs/basics.tex
\section{Predetermined stepsizes and smooth convex interpolation}\label{app:basics}
\subsection{Proof of Proposition~\ref{prop:silver}}\label{app:benchmark}
The Silver Stepsize Schedule~\citep{ap2} gives the upper bound. Choose the largest length $2^j-1\le T$ and append zeros. For the lower bound fix a predetermined rule at $d=T+1$ and $x_0=0$. Its list is now fixed, even if it depends on $L,R,T$ and the dimension. For every $T\ge1$, $L>0$ and real list $(h_i/L)_{i=0}^{T-1}$, \citet[Theorem~1.1]{jh} give
\[
 \sup_{d,f,x^\star,u_0}\frac{2(f(u_T)-f^\star)}{L\|u_0-x^\star\|^2}\ge c_1 T^{-s},
\]
where $c_1>0$ is absolute and the supremum ranges over all finite dimensions, convex $L$-smooth objectives, minimizers and starts $u_0\ne x^\star$. Choose an instance with $r=\|u_0-x^\star\|$ and gap at least $(c_1/4)Lr^2 T^{-s}$.

Restrict this instance to the affine space $u_0+V$ with
\[
 V=\operatorname{span}\{x^\star-u_0,\nabla f(u_0),\dots,\nabla f(u_{T-1})\}.
\]
It contains all iterates and the minimizer. Projection preserves every queried gradient. Translate the start to zero, embed $V$ isometrically in $\R^{T+1}$ and extend the function constantly on orthogonal directions. For the resulting function $\tilde f$, use $a^{-2}\tilde f(az)$ with $a=r/R$. The initial distance is now $R$, the smoothness bound is unchanged and the gap scales by $a^{-2}$. The normalized lower bound follows. The inequality $p>s$ is equivalent to $2^{51}>(1+\sqrt2)^{40}$.
\subsection{Interpolation inequalities along a gradient trajectory}\label{sec:id}
Use coordinates $(x-x_0)/R$ and divide values by $LR^2$ so that $L=R=1$.
Write $g_i=\nabla f(x_i)$, $G_i=\|g_i\|^2$, $y_i=x_i-g_i$ and
$p_i=f_i-G_i/2$. By smooth convex interpolation~\citep{thg}, for any shifted observation $(v,w)=(y_j,p_j)$
or the minimizing pair $(x^\star,f^\star)$,
\[
 w\ge p_i+\langle g_i,v-y_i\rangle .
\]
Indeed, apply a unit descent step at $x_j$ to
$f-\langle g_i,\cdot\rangle$ and use its minimum at $x_i$.
The same proof uses $x_j=x^\star$ for the minimizing pair.

\grouphead{The signed quantity.}
At observation $i$ let $t_i=1+\sum_{j<i}h_j$. A block from observation
$k$ through $e$ has mass $M=t_e-t_k+1$ and signed quantity
\[
 C=\sum_{i=k}^{e-1}h_i[2(f_i-f_e)+(1-h_i)G_i]-M(M-1)G_e .
\]
For any $(v,w)$ satisfying the support inequalities above for $k\le i\le e$,
telescoping squared distances with a final unit step for analysis gives
\begin{equation}\label{eq:D}
 \|x_k-v\|^2-\|y_e-v\|^2-2M(p_e-w)-M^2G_e\ge C.
\end{equation}
The difference between the two sides equals
\[
 2\sum_{i=k}^e \beta_i\big[w-p_i-\langle g_i,v-y_i\rangle\big],
 \qquad \beta_i=h_i\ (i<e),\quad\beta_e=1.
\]
Each summand is nonnegative by the support inequality. Thus for a block starting at the initial point
\begin{equation}\label{eq:root}
 C+2M(f_e-f^\star)\le1 .
\end{equation}

\grouphead{Two scalar arguments.}
Define $\pl_{-1}=0$ and
\[
 \pl_i(u,v)=2f_i+\sum_{j<i} h_j[2f_j+(1-h_j)G_j]
           +(u+v-2t_i)p_i-(u-t_i)(v-t_i)G_i .
\]
The sum uses the whole trajectory to date. Substitution gives
\begin{equation}\label{eq:eval}
 C=(\pl_e-\pl_{k-1})(t_e-M,t_e-M).
\end{equation}
For $k>0$ the preceding observation contributes exactly the term for
$h_{k-1}$ when $\pl_{k-1}$ is evaluated at $(t_k-1,t_k-1)$.

\begin{lemma}[Nonnegativity of the endpoint comparison]\label{lem:R}
For observations $i<j$ with $h_i\ge1$,
$\displaystyle R_{ij}:=(\pl_i-\pl_j)(t_i,t_j)\ge0$.
\end{lemma}
\begin{proof}
Let $u=h_i-1$ and let $B,C'$ be the mass and signed quantity of the
block $i+1,\ldots,j$. Its starting point is $y_i-u g_i$.
The definition gives
\[
 R_{ij}=(B-u)(p_i-p_j)+u^2G_i-B^2G_j-C'.
\]
Average \eqref{eq:D} for that block at $(y_i,p_i)$ and $(y_j,p_j)$.
This gives $C'\le u^2G_i-B^2G_j+B(p_i-p_j)-u\langle g_i,y_i-y_j\rangle$.
Now use $u\ge0$ and $\langle g_i,y_i-y_j\rangle\ge p_i-p_j$.
\end{proof}

\grouphead{What is observable.}
The time $t_i$ and the scalar sum in $\pl_i$ can be updated after
each step. An earlier polynomial can thus be evaluated at any two
known times, including a planned end time. This does not require the
function value or gradient at that future time.

%% file: proofs/elementary.tex
\needspace{14\baselineskip}
\section{Proof of Proposition~\ref{prop:elementary}}\label{app:elementary}
Use the time and polynomial of Appendix~\ref{app:basics}. We give each block forward coordinates $[0,1]$ by writing $P_i(u,v)=\pl_i(t_e-M+Mu,t_e-M+Mv)$. An interval $[l,r]$ has mass $(r-l)M$ and ends at $r$. A gap of width $z$ requires a connector $1+Mz$. For a difference $Q$ of consecutive child endpoint polynomials, $Q(l,l)$ equals the signed quantity of the latter child by~\eqref{eq:eval}. For the first child use the polynomial of the observation preceding the parent, with $\pl_{-1}=0$ at the root.

\subsection{Two-block composition}
Let $\lambda_x=x^{-2}-1$. For every $Q$ in the span of $1,u+v,uv$, expansion gives
\begin{equation}\label{eq:affine}
 Q(0,0)+\lambda_x Q(a(x),1)=x^{-2}Q(1-x,1-x).
\end{equation}
Use children $[0,a(x)]$ and $[1-x,1]$ and let $Q$ be the right endpoint polynomial minus the left endpoint polynomial. Then $Q(0,0)=C-C_{\rm left}$ and $Q(1-x,1-x)=C_{\rm right}$. Lemma~\ref{lem:R} gives $Q(a(x),1)\le0$, proving the split inequality in Section~\ref{sec:elementary}.

\subsection{The cost of restoring the omitted block}
For $0<\delta<1/6$ run the first two children of masses $\sigma^2M$ and $\sigma(\sigma-\delta)M$ with connector $1+\sigma^3M$. On the skip branch take connector $1+\sigma(1-\delta)XM$ and a right child of mass $XM$. As $a(X)=\sigma(1-\delta)$, the split inequality gives
\[
 C\ge C_P+X^{-2}C_R .
\]
On the fill branch take a unit connector, a child $F$ of mass $\sigma\delta M$, connector $1+\sigma^2M$, and a right child of mass $\sigma M$. We claim
\begin{equation}\label{eq:fill}
 C\ge C_P+H/\gamma+\delta^{-2}C_F+\sigma^{-2}C_R .
\end{equation}
Rescale to the full left block of mass $\sigma M$. The endpoints of children $1,2,F$ now have coordinates $\sigma,1-\delta,1$. Set $Q=P_2-P_1$ and $D=P_F-P_2$ in these coordinates. Since $Q(0,0)=C_P-C_1$ and $Q(1-\sigma,1-\sigma)=C_2$, equation~\eqref{eq:affine} gives $H=\lambda_\sigma Q(\sigma,1)$. Two applications of Lemma~\ref{lem:R} yield
\[
 D(\sigma,1)\le-Q(\sigma,1),\qquad D(1-\delta,1)\le0 .
\]
Since $\sigma<a(\delta)<1-\delta$, affine interpolation gives
\[
 D(a(\delta),1)\le-\theta Q(\sigma,1),\qquad
 \theta=\frac{1-\delta-a(\delta)}{1-\delta-\sigma}.
\]
Use~\eqref{eq:affine} for $D$ with $x=\delta$. Then $D(0,0)\ge\delta^{-2}C_F+H/\gamma$ with $\gamma=\lambda_\sigma/(\lambda_\delta\theta)$. The outer silver split gives~\eqref{eq:fill}.

\subsection{Strict decrease and explicit parameters}
At $\nu_0=1/s$ we have $\sigma^{\nu_0}=1/2$. Since $\gamma=O(\delta)$, $X(0)=\sigma$ and $X'(0)=\sigma$, the term multiplied by $\gamma$ in $W$ is $o(\delta)$. The remaining terms give
\[
 \partial_{\delta+}W(0,\nu_0)
 =\nu_0\left(-\frac1{4\sigma}+\frac12\right)=-\nu_0\sigma/4 .
\]
For small fixed $\delta>0$ the inequality $W<1$ persists by continuity for some $\nu<\nu_0$.

For an explicit choice set $\delta=1/100$, $\nu=1/(s+10^{-4})$ and $b=\sigma^\nu$. Then $0<\nu_0-\nu<10^{-4}$. Since $1/\sigma<e$,
\[
 \tfrac12<b<\tfrac12 e^{1/10000}\le\frac1{2(1-1/10000)}<0.50006 .
\]
Also $\nu>3/4$ since $b^4<0.501^4<0.4^3<\sigma^3$. Direct substitution gives
\[
 X/\sigma=1+\frac{\delta}{1-\delta\sigma/(1+\sigma)}<1+1.01\delta,\qquad
 0<\gamma<3\delta.
\]
Using concavity of $x^\nu$ and $(\sigma\delta)^\nu+\sigma^\nu-X^\nu\le b\delta^\nu$ gives
\[
 W\le 2b^2+b-b\delta\left[\nu(b/\sigma-1.01)-3\delta^\nu\right].
\]
Here $b/\sigma>1.2$ and $\delta^\nu<1/30$, so the bracket exceeds $0.0425$. Hence $W<1.00019-0.005\cdot0.0425<1$.

\subsection{Induction and oracle budget}
For $1\le M<1/(\sigma\delta)$ use $n=\lceil M\rceil$ observations with $n-1$ equal steps summing to $M-1$. At $M=1$ the step list is empty. Otherwise the common step $h\le1$ gives $G_i\ge G_{i+1}$ by cocoercivity and $f_i-f_{i+1}\ge h(G_i+G_{i+1})/2\ge hG_e$ by interpolation. Substituting $f_i-f_e\ge(e-i)hG_e$ into~\eqref{eq:credit} gives $C\ge0$. Since $M<250$ and $M^{1-\nu}<4$, this proves~\eqref{eq:one-bound} with $K=5$.

For larger $M$, call the first two children at prices $\tau,\sigma^2\tau$. Apply~\eqref{eq:skip-score}. On skip the right child has price $X^2\tau$. On fill the two remaining prices are $\delta^2\tau$ and $\sigma^2\tau$. Every child has mass in $[1,M/2]$. Multiply the child estimates by the ratio of parent price to child price. The two common terms then contribute $C_P+H$, and the remaining signed terms contribute at most $C-C_P-jH/\gamma$ on branch $j$. Thus
\[
 \tau n\le C+K\tau M^\nu W_j+(1-j/\gamma)H
 \le C+K\tau M^\nu W\le C+K\tau M^\nu .
\]
The second inequality uses the smaller score and its weighted average. For $T\ge10$ take $\tau=2/T$ and $M=(T/10)^{1/\nu}$. By~\eqref{eq:root}, $n/T+M(f_e-f^\star)\le1$. Use $n-1$ internal updates and pad with zero steps. For $T<10$ zero steps suffice by the initial gap bound $1/2$. Restoring $LR^2$ proves Proposition~\ref{prop:elementary}.

%% file: proofs/recursion.tex
\needspace{14\baselineskip}
\section{Proof of Theorem~\ref{th:main}}\label{app:recursion}
\subsection{Propagation of endpoint comparisons}\label{sec:split}

Let $i_0$ denote the first observation of the block. The scalar $k$ below is $k^\prime$ in Section~\ref{sec:composition}. A block is either ordinary, denoted by $\un$, or given an earlier
observation $o<i_0$ with $h_o\ge1$ and a parameter $a\in(0,1)$ satisfying
\[
  (t_e-t_o)/M=x,\qquad x=2/(1+a).
\]
Call $o$ the anchor. The end time $t_e=t_{i_0}-1+M$ is fixed on entry,
even though the index $e$ depends on future observations. Our bounds
use the quantities
\[
 D_{\un}=C,\qquad D_a=C+\theta R_{oe},\qquad \theta=1-a^2 .
\]
Thus $D_a\ge C$ and an anchor remains usable after other blocks intervene.

\grouphead{Coordinates of a block.}
Write $P_i(u,v)=\pl_i(t_e-Mu,t_e-Mv)$, so, unlike Appendix~\ref{app:elementary}, time runs from coordinate
$1$ down to $0$. A child occupying $[l,r]$ has mass $(r-l)M$ and ends
at $l$. A subsequent child starting at $r'\le l$ uses the connector
$1+M(l-r')$. The first child starts at $1$ and the last ends at $0$.
This makes the masses correct and the observation counts additive.
If $Q$ is the difference of the endpoint polynomial and its predecessor
block's endpoint polynomial, \eqref{eq:eval} gives $Q(r,r)=C_{\rm child}$.
For the first child use $P_{i_0-1}$ as predecessor.

Every $Q$ is a linear combination of $1,(u+v)/2,uv$.
Write $v(u,z)=(1,(u+z)/2,uz)$, and $Q[\eta]$ for the linear form
with those coefficients applied to $\eta\in\R^3$.
Thus $Q[v(u,z)]=Q(u,z)$. In particular
$C=\sum Q(1,1)$, summed over all children.

\grouphead{Entering from an ordinary block.}
For $a\in(0,1)$ let $b=(1-a)/(1+a)$.
Run a left child of mass $bM$ and a right child of mass $aM$,
with connector $1+abM$. Give the right child the left endpoint as
anchor, since $(1-b)/a=2/(1+a)$. Then
\begin{equation}\label{eq:enter}
   C=C_{\rm left}+a^{-2}D_{a,{\rm right}} .
\end{equation}
Indeed, for the right child $R_{{\rm left},e}=-Q(1-b,0)$ and
$v(1,1)+(a^{-2}-1)v(1-b,0)=a^{-2}v(a,a)$.

\grouphead{Starting a block with an anchor.}
Choose $V>1$, put
\[
 k=(V+1)/2,\quad b=1/k,\quad J=2k-a,\quad
 g=(1-a)/(k-a),\quad h=1-g,\quad \lambda=V^2-1 .
\]
Here $g,h$ are weights. Run two ordinary children from $1$ to $b$ and
from $1/V$ to $z_0$, respectively, where $1/J<z_0<1/V$ is specified
in Section~\ref{sec:branches}. Use subscripts $1,2$ for their endpoints.
The observations so far determine
\begin{equation}\label{eq:H}
 H=\theta(P_o-P_2)(x,0)+(g/h)\lambda (P_2-P_1)(b,0).
\end{equation}
Both arguments of every polynomial use known times.

\grouphead{Choosing the weights.}
In the three coordinates above, adding the anchor term to $C$ replaces
the coefficient vector for the last part of the block by
$v(1,1)-\theta v(x,0)=(a^2,a,1)$. This is a single evaluation
at a larger scale. A second comparison, this time from endpoint 1,
will change this vector to $(J^2,J,1)$ on path B. On path A we
instead use a larger multiple of the original comparison. This leaves
a quadratic with two distinct roots. The four pieces on that path
are chosen by spacing its square roots geometrically.

\subsection{Two continuations with opposite corrections}\label{sec:branches}
Locally in this subsection let $W=k+a(k-1)$ and $\Phi(z)=1-2kz+Wz^2$. Put $c=3/8$,
$r=(1-c)/(1+c)=5/11$. For $i=0,\ldots,4$ define
\[
 d_i=r^{4-i},\qquad
 z_i=\frac{1-d_i^2}{k+\sqrt{k^2-W(1-d_i^2)}} .
\]
Thus $\Phi(z_i)=d_i^2$, $z_0>\cdots>z_4=0$ and $k^2-W=(k-1)(k-a)>0$.

\grouphead{Path A.}
For $i=1,\ldots,4$ take a child from
$s_i=z_i+(1+c)(z_{i-1}-z_i)/2$ to $z_i$.
Give it the preceding endpoint as anchor and parameter $c$.
Put $\mu_i=(d_{i-1}+d_i)^2/(z_{i-1}-z_i)^2$.
\grouphead{Path B.}
Take a single child from $1/J$ to zero. It can use endpoint 1 as anchor
with parameter $a/J$, since $Jb=2/(1+a/J)$.

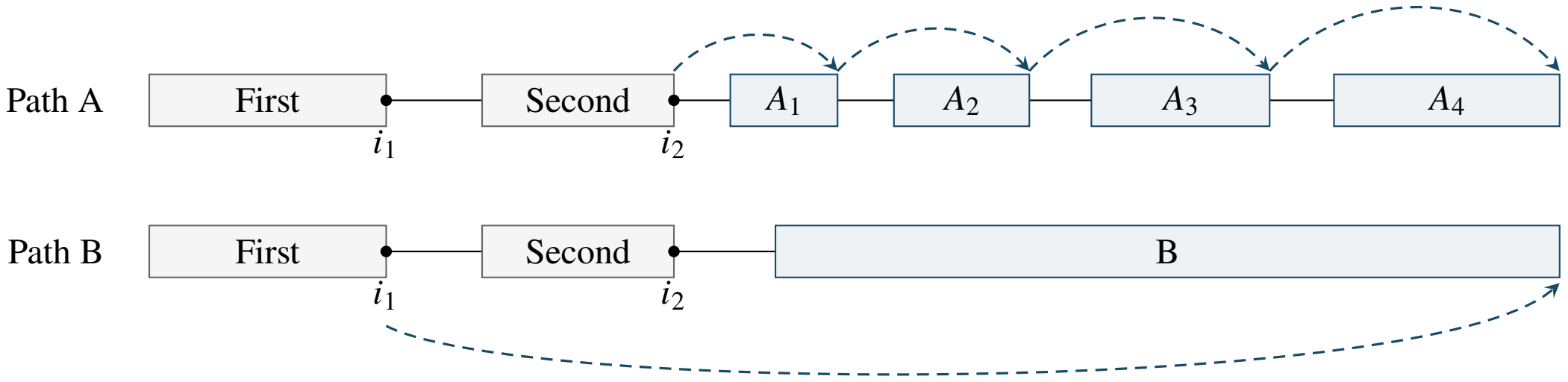
\begin{figure}[htb]
\centering
\begin{tikzpicture}[x=1cm,y=1cm,font=\small,
  common/.style={draw=black!60,fill=black!4},
  child/.style={draw=link,fill=link!7},
  refarc/.style={draw=link,densely dashed,->,>=stealth,semithick}]
\foreach \y/\pathlabel in {0/A,-1.34/B}{
  \node[anchor=east] at (-0.28,\y) {Path \pathlabel};
  \draw (0,\y)--(12.5,\y);
  \draw[common] (0,\y-0.23) rectangle (2.1,\y+0.23) node[midway] {First};
  \draw[common] (2.95,\y-0.23) rectangle (4.65,\y+0.23) node[midway] {Second};
  \foreach \x/\lab in {2.1/i_1,4.65/i_2}{
    \fill (\x,\y) circle (1.45pt);
    \node[below=4pt] at (\x,\y) {$\lab$};
  }
}
\foreach \i/\x/\xx/\prev in {1/5.15/6.1/4.65,2/6.6/7.8/6.1,3/8.35/9.93/7.8,4/10.5/12.5/9.93}{
  \draw[child] (\x,-0.23) rectangle (\xx,0.23) node[midway] {$A_{\i}$};
  \draw[refarc] (\prev,0.26) to[out=48,in=132] (\xx,0.26);
}
\draw[child] (5.55,-1.57) rectangle (12.5,-1.11) node[midway] {B};
\draw[refarc] (2.1,-2) .. controls (3.3,-2.62) and (11.4,-2.62) .. (12.5,-1.62);
\end{tikzpicture}
\caption{Anchor comparisons for the two continuations, shown schematically in execution order. Each dashed arrow joins an anchor to the endpoint it compares with. On B the comparison uses $i_1$ and spans the second common child.}\label{fig:anchors}
\end{figure}

\begin{lemma}\label{lem:two}
With $C_{\rm com}=C_1+V^2 C_2$,
\begin{align}
 D_a &\ge C_{\rm com}-(h/g)H+\sum_{i=1}^4\mu_i D_{c,A_i}
       &&\text{on A},\label{eq:A}\\
 D_a &= C_{\rm com}+H+J^2 D_{a/J,B}
       &&\text{on B}.\label{eq:B}
\end{align}
One may replace $D_{a/J,B}$ by $C_B$ in the lower bound.
\end{lemma}
\begin{proof}
Use $Q$ for the endpoint difference of each child after the first two.
By $v(1,1)+\lambda v(b,0)=(V^2,V,1)$, the first two contribute
$C_{\rm com}-\lambda(P_2-P_1)(b,0)$ to $C$.
On B subtract $(\lambda/h)R_{1e}$ from $D_a$ and expand.
The shared part becomes $C_{\rm com}+H$, and the remaining vector is
\[
 v(1,1)-\theta v(x,0)+(\lambda/h)v(b,0)=(J^2,J,1).
\]
It contributes $J^2 C_B$. Restore the comparison using
$\lambda/h=J^2-a^2$ to get \eqref{eq:B}.

On A subtract $(\theta/g)R_{oe}\ge0$. The shared part becomes
$C_{\rm com}-(h/g)H$. Every remaining $Q$ has vector
$v(1,1)+(\theta h/g)v(x,0)=(W,k,1)$. For the $i$th such child put
$u=z_{i-1}$, $v_0=z_i$. Then
\[
 (W,k,1)+(\mu_i-W)v(u,v_0)=\mu_i v(s_i,s_i).
\]
To see this, compare first coordinates and apply the linear forms
$(t^2,-2t,1)$ at $t=u,v_0$. The two equalities are exactly
$\Phi(t)=\mu_i(t-s_i)^2$. Also
$\mu_i c^2\ge W$ since $(\sqrt{\Phi})'^2=W+(k^2-W)/\Phi$
and $|d_i-d_{i-1}|=c(d_i+d_{i-1})$. As $-Q(u,v_0)$ is the comparison
for that child, $Q[(W,k,1)]\ge\mu_i D_{c,A_i}$. This proves \eqref{eq:A}.
\end{proof}

In particular there is no duplication of credit. On A each child gets
$\mu_i(1-c^2)$ of its own comparison coefficient $\mu_i-W$.
On B the comparison from endpoint 1 spans the second ordinary child
as well. Lemma~\ref{lem:R} allows the full intervening trajectory.

\subsection{Verification of the four anchor parameters}\label{sec:work}
The ordinary split introduces $a_0=5/12$, and the four children on A all use $c=3/8$.
For either input, B maps $a$ to $a/J=a/(V+1-a)$ with $V=11/5$, giving $25/167$ and $15/113$, respectively. For these last two types we discard the next B comparison by Lemma~\ref{lem:two} and use an ordinary child. This closes the recursion on four anchor types.

We choose the allowances relative to $F_{\un}=1$ so that both the ordinary split and the weighted cost of each anchored split satisfy their bounds. Four geometric intervals on A and the rational exponent $p=51/40$ suffice for these inequalities, which we verify by integer comparisons below.

\begin{center}
\captionsetup{type=table}\caption{Anchor parameters and certified bounds. The last column gives a lower bound on $10^6(F_a-gW_A-hW_B)$.}\label{tab:parameters}
\begin{tabular}{@{}ccccrr@{}}
\toprule
$a$ & $V$ & $F_a$ & Type of B & Upper bound on $gW_A+hW_B$ & Margin ($10^{-6}$)\\
\midrule
$5/12$   & $11/5$ & $0.99625$ & $25/167$ & $0.996240646$ & $9.354$\\
$3/8$    & $11/5$ & $0.99625$ & $15/113$ & $0.996079849$ & $170.151$\\
$25/167$ & $7/3$  & $0.99647$ & $\un$ & $0.996437460$ & $32.540$\\
$15/113$ & $7/3$  & $0.99647$ & $\un$ & $0.996444811$ & $25.189$\\
\bottomrule
\end{tabular}
\end{center}
An ordinary block uses \eqref{eq:enter} at $a=a_0=5/12$.
There $b=7/17$ and
\begin{equation}\label{eq:wc0}
    (7/17)^{1/p}+F_{5/12}(5/12)^{1/p}\le 0.99998936330<1 .
\end{equation}
At an anchored block list the relative masses in order,
\[
 \big(1-b,\ 1/V-z_0,\ s_1-z_1,\ s_2-z_2,\ s_3-z_3,\ s_4-z_4,\ 1/J\big).
\]
They all lie in $(1/500,1/2)$ and $1/J<z_0<1/V$.
Let $u_i$ denote the corresponding upper bounds in Table~\ref{tab:mass}, after division by $10^8$. All terminating decimals
in the tables and inequalities are exact.

\begin{center}
\captionsetup{type=table}\caption{Integer entries $10^8u_i$ for each child, where $u_i\ge (M_i/M)^{1/p}$. The first two children are common to A and B.}\label{tab:mass}
\small
\begin{tabular}{@{}crrrrrrr@{}}
\toprule
$a$ & First & Second & $A_1$ & $A_2$ & $A_3$ & $A_4$ & B\\
\midrule
$5/12$ & 46334756 & 8971565 &1004666 &3392409 &10760860 &28987393 &44804476\\
$3/8$ & 46334756 &9339640 &991374 &3350526 &10662286 &28906455 &44285346\\
$25/167$ &48740524 &10320617 &876080 &2977087 &9670024 &27416639 &40322795\\
$15/113$ &48740524 &10434427 &872324 &2964999 &9639347 &27387775 &40155141\\
\bottomrule
\end{tabular}
\end{center}
Define
\[
 W_A=u_1+u_2+F_c\sum_{i=3}^6 u_i,\qquad
 W_B=u_1+u_2+F_{\text{type of B}}u_7 .
\]
Substitution of the rational bounds gives the margins in Table~\ref{tab:parameters} and hence
\begin{equation}\label{eq:wc}
 gW_A+hW_B<F_a \qquad\text{for each of the four types.}
\end{equation}

\grouphead{Verifying the numbers.}
For each $z_i$ enclose the square root in its denominator between
$n/10^{12}$ and $(n+1)/10^{12}$ using the integer square root of the
floor of $10^{24}$ times the radicand. Use $z_4=0$ exactly. Subtract
the lower endpoint of the smaller knot from the upper endpoint of the
larger knot when bounding a difference above. For each upper mass $m'$
the test is $u_i^{51}\ge(m')^{40}$. For \eqref{eq:wc0} the same test
gives $(7/17)^{1/p}\le 0.49861348$ and $(5/12)^{1/p}\le 0.50326312$.
The file \texttt{check.py} performs the rational checks, including the
lower mass bounds and the ordering of all intervals.

\subsection{Decision rule and proof of the rate}\label{sec:proof}
Give a block its type $a$ (possibly $\un$), its mass $M\ge1$ and a positive
price $\tau$. The algorithm below bounds its number of observations $n$ by
\begin{equation}\label{eq:ind}
    n\le K F_a M^{1/p}+D_a/\tau,\qquad K=5/2.
\end{equation}
This holds at any starting point. For an anchored type the given
observation must meet the conditions of Section~\ref{sec:split}.

\grouphead{Base case, $M<M_0=500$.}
For $M<15$ take $\lceil M\rceil$ observations with equal steps summing
to $M-1$. At $M=1$ make one observation. For $15\le M<500$ first apply
three levels of the equal split \eqref{eq:enter} at $a=\rho^{-1}$,
$\rho=1+\sqrt2$, and use the same equal-step rule on all eight pieces.
Each piece has mass $B=M/\rho^3\in[1,36)$.

The equal steps are at most one. They give nonincreasing gradient norms
by cocoercivity. Interpolation gives
$f_i-f_{i+1}\ge h_i(G_i+G_{i+1})/2\ge h_iG_e$ inside an equal-step piece.
Substitution gives $C\ge0$, since
$\sum_i h_i(2\sum_{j\ge i}h_j+1-h_i)=B(B-1)$ over its updates.
Thus $D_a\ge C\ge0$ also after the three levels by \eqref{eq:enter}.
On $1\le B\le36$, $\lceil B\rceil\le B+1\le2.3B^{1/p}$ by concavity
and the two endpoint tests. Since $8\cdot2.3/\rho^{3/p}<K\cdot0.99625$,
this proves \eqref{eq:ind}.

\grouphead{Recursion, $M\ge500$.}
Each child receives its prescribed mass and the price $\tau$ divided by
its coefficient in the corresponding lower bound for $D_a$.
Thus for an ordinary parent use the split \eqref{eq:enter} with $a'=5/12$,
an ordinary left child at price $\tau$ and right child of type $a'$ at
price $(a')^2\tau$. Summing their bounds proves \eqref{eq:ind} by
\eqref{eq:enter} and \eqref{eq:wc0}.

For an anchored parent first run the two ordinary children at prices
$\tau,\tau/V^2$. Compute \eqref{eq:H} and choose the larger score,
breaking ties in favor of A,
\[
 S_A=K M^{1/p}(F_a-W_A)-\frac hg\frac H\tau,\qquad
 S_B=K M^{1/p}(F_a-W_B)+\frac H\tau .
\]
On A use type $c$ and price $\tau/\mu_i$ for child $A_i$.
On B use the type in the table and price $\tau/J^2$.
All connector steps are specified by the coordinates in Section~\ref{sec:split}.
Child masses are at least one and less than $M/2$, so the recursion terminates.
By \eqref{eq:wc}, $gS_A+hS_B\ge0$. Summing \eqref{eq:ind} over the
selected path $I$ and using Lemma~\ref{lem:two} gives
\[
 n\le K F_a M^{1/p}+D_a/\tau-S_I\le K F_a M^{1/p}+D_a/\tau.
\]
Only the chosen path requires any further observations.

For fixed $T$, the finitely many possible trees use scalar arithmetic and comparisons of continuous functions of the observed values and squared gradient norms. With the stated tie rules these choices are Borel measurable. This also applies to the exponential scores below and the perturbation in Appendix~\ref{app:elementary}. On histories inconsistent with the construction one may default to zero steps.

\begin{proof}[Proof of Theorem~\ref{th:main}]
For $T\ge5$ start with an ordinary block of mass $(T/5)^p$ and
price $2/T$. By \eqref{eq:root}, $C\le1$. Hence \eqref{eq:ind} gives
$n\le T$ and, since $n\ge0$, $C\ge-1$. Thus \eqref{eq:root} gives
$f_e-f^\star\le1/M$. The $n$ observations require $n-1$ internal updates.
Pad with zero steps to return this same point at $T$. For $T<5$ use
zero steps throughout, since the initial gap is at most $1/2$.
Restore $LR^2$.
\end{proof}

%% file: proofs/horizon.tex
\needspace{14\baselineskip}
\section{Proof of Theorem~\ref{th:sharp}}\label{app:horizon}
\subsection{Reducing the leading constant}\label{sec:terminal}
We improve the constant in Theorem~\ref{th:main} by replacing the fixed price in Appendix~\ref{sec:proof}
with a running score and saving observations for a final sequence of blocks.

We continue in normalized units. Put $p=51/40$ and $r=5/16$.
All the finite checks for Sections~\ref{sec:terminal}--\ref{sec:budget}
are given in \texttt{budget\_check.py}.

\grouphead{A terminal block.}
A block starting at $X$ and ending at $e$ has terminal weight $B$ and
correction $Z$ if
\[
        2B(f_e-w)\le\|X-v\|^2-Z
\]
for every pair $(v,w)$ above the shifted supports of the block.
One observation has weight $1$ and correction zero by the support
inequality and completing the square.

Suppose an ordinary prefix of mass $M$ with signed quantity $C$ precedes
such a terminal block. The combined weight $W$ and connector are
\begin{equation}\label{eq:terminal}
 W=P(M,B)=2M+\tfrac12\big(B+\sqrt{B(B+8M)}\big),\qquad
 t=\sqrt{B/W},\qquad h_{\rm connector}=1+Mt .
\end{equation}
The combined correction is $C+Z/t^2$. Indeed, let $y,\pi,g$ be the
shifted point, shifted value and gradient at the end of the prefix.
The terminal block starts at $y-Mt g$. Apply its bound to
$(tv+(1-t)y,tw+(1-t)\pi)$, which is above all its shifted supports,
then divide by $t^2$. Since $W(1-t)=2M$,
\[
 \begin{aligned}
  2W(f_e-w)
  &\le \|y-v-Mg\|^2+4M(\pi-w)-Z/t^2\\
  &\le \|y-v\|^2+2M(\pi-w)+M^2\|g\|^2-Z/t^2.
 \end{aligned}
\]
Use \eqref{eq:D} on the prefix. This argument works with every signed
$C$ and every realized path.

\grouphead{Fixed schedules for small horizons.}
Let $S_n$ be the ordinary mass from balancing $n$ observations and
$B_n$ the corresponding terminal construction below. Take $S_1=B_1=1$.
For $n\ge2$ set $a=S_{\lfloor n/2\rfloor}$, $b=S_{\lceil n/2\rceil}$,
$j=\max(1,\lfloor rn\rfloor)$, and
\begin{equation}\label{eq:fixed}
 S_n=\frac{a+b+\sqrt{a^2+6ab+b^2}}2,\qquad
 B_n=P(S_{n-j},B_j).
\end{equation}
Use connector $1+ab/S_n$ to join the two ordinary blocks. This is
\eqref{eq:enter} at parameter $b/S_n$ and gives $C\ge0$ by induction.
Hence $B_n$ has nonnegative correction. For $1\le T\le20000$ the
integer check in Section~\ref{sec:mass} gives $B_{T+1}\ge(9/4)T^p$.
This proves Theorem~\ref{th:sharp} there. The final point of a fixed
schedule is used only in the analysis and needs no query.

\subsection{Terminal weights and observation counts}\label{sec:mass}

\grouphead{Choosing an exact mass.}
With at most $n$ observations we can realize every $M\in[1,S_n]$
with $C\ge0$. At $1$ use one observation. Up to $\rho=1+\sqrt2$
use one step $h=M-1$. Indeed interpolation gives
$C\ge h[(G_0-G_1)+(1-h)\|g_0-g_1\|^2]$ and
$G_0-G_1\ge(2/h-1)\|g_0-g_1\|^2$ for $h>0$.
Above $\rho$ vary the two masses in \eqref{eq:fixed} continuously
from $(1,1)$ to $(a,b)$ along the segment, and apply the construction
recursively. The join is strictly increasing along every nonconstant segment of this form, so the scalar parameter is unique.

\grouphead{Integer bounds.}
Compute lower bounds $\underline S_n,\underline B_n$ by \eqref{eq:fixed}
through $20001$, rounding down to multiples of $10^{-9}$ after each
join. Both joins are increasing. For instance, for grid numerators
$u,v$ in the ordinary join, the new numerator is
$\lfloor(u+v+\lfloor\sqrt{u^2+6uv+v^2}\rfloor)/2\rfloor$.
The tests give $\underline B_{T+1}^{40}\ge(9/4)^{40}T^{51}$ for
$1\le T\le20000$. Also $\underline S_{8568}\ge10^5$.
For $M<10^5$ take the least $n$ with $\underline S_n\ge M$.
With $c_0=1.034$ the tests give
\begin{equation}\label{eq:pieces}
 n\le\begin{cases}
 c_0 M^{1/p}+1,&1\le M<200,\\
 c_0\cdot 0.99625\, M^{1/p},&200\le M<10^5.
 \end{cases}
\end{equation}
For $n>1$ it suffices to check these inequalities at the lower end
of each nonempty intersection with $(\underline S_{n-1},\underline S_n]$.
Take 51st powers after moving the additive one to the left.

\grouphead{For $T>20000$.}
Define $E=(T-6)/(1.006c_0)$ and $E_j=r^j E$ for $j\ge0$.
Use ordinary prefixes of masses
\[
 M_j=((1-r)E_j)^p
\]
as long as $M_j\ge1$. Finish with the fixed two-observation block
of weight $4$. Combine backwards by \eqref{eq:terminal}.
These parameters are all fixed before the first observation.
The weight of the entire method satisfies
\begin{equation}\label{eq:wt}
 W\ge w E^p,\qquad
 w=\frac{2(1-r)^p}{1-r^{p/2}}>2.3689 .
\end{equation}
Indeed, at the first omitted $j$, $w E_j^p<2/(1-r^{p/2})<4$.
Since $W=2M+\sqrt{BW}$ in each join, the lower bound propagates
with equality at the proposed weights.

Within each prefix use the ordinary and anchored splits of
Sections~\ref{sec:split}--\ref{sec:work} down to mass below $10^5$,
then use \eqref{eq:pieces}. Section~\ref{sec:budget} specifies the decision rule. Every child of a split has mass above $200$. Only entire
prefixes can need the additive one in \eqref{eq:pieces}. There are
at most four such prefixes since $r^{-4}>200^{1/p}$. Together with the
final two observations this explains the six in $E$.

\grouphead{How sharp is the terminal weight?}
For this construction, $W=1+2\sum_i h_i$. This holds for a single
observation, and \eqref{eq:terminal} gives $W=B+2M(1+t)$.
The value of $W$ is fixed before the first query here. Thus there is a
single normalized one-dimensional example valid for every path. Take
$x_0=1$, $f(0)=0$ and $f'(x)=\min\{\max\{x,0\},1/W\}$. Every step uses
gradient $1/W$, since all steps are nonnegative and
$x_T=1-(W-1)/(2W)\ge1/W$. Hence $f(x_T)-f^\star=1/(2W)$.
Section~\ref{sec:budget} gives at most $1.0008/(2W)$ for this rule. This example
uses the prescribed total length and does not lower-bound other rules.

\subsection{Pathwise control of the observation count}\label{sec:budget}
Write $I\in\{A,B\}$ for a decision at an anchored block of mass $m$.
Here $W_A,W_B$ are the relative costs from Section~\ref{sec:work}.
Define the signed corrections $\eta_A=-(h/g)H,\ \eta_B=H$ and set
\[
 \bar W=gW_A+hW_B,\quad
 y_I=\frac{m^{1/p}}{E}(W_I-\bar W),\quad
 \ell=\frac{m^{1/p}}{E}|W_A-W_B|.
\]
Both $\eta_I$ and $y_I$ have weighted mean zero with weights $(g,h)$.

Give this decision a positive multiplier $\omega$. Start with $1$.
At a terminal join transmit the incoming multiplier to the prefix and
divide it by $t^2$ for the remaining terminal block. Within any prefix
multiply by the child's coefficient in \eqref{eq:enter},
\eqref{eq:A} or \eqref{eq:B}. In particular the first two children
have coefficients $1,V^2$ independent of the later choice at their parent.

\grouphead{Three running sums.}
Initialize $Y,U,\mathcal L$ at zero. At each decision add
$y_I,\ell^2,\omega\eta_I$, respectively. For any completed path,
the total number of observations $n$ and the final gap obey
\begin{equation}\label{eq:path}
 n\le 6+c_0 E(1+Y),\qquad 2W(f_e-f^\star)\le 1-\mathcal L .
\end{equation}
For the first inequality allocate $c_0 F_a m^{1/p}$ to each block.
Ordinary splits stay within their allocation by \eqref{eq:wc0}.
An anchored split increases it by at most
$c_0 m^{1/p}(W_I-F_a)\le c_0 E\, y_I$, by \eqref{eq:wc}.
Sum over the tree, using $\sum M_j^{1/p}\le E$ and \eqref{eq:pieces}.
For the second inequality expand the terminal corrections through
the same tree. Each leaf has $D_a\ge C\ge0$. Every internal correction
contributes $\omega\eta_I$. Apply the terminal bound at the minimizer.

\grouphead{A uniform bound on $U$.}
In order $\un,5/12,3/8,25/167,15/113$ put $K_a=19,55,27,30,39$.
The sum of $\ell^2$ inside a block of type $a$ is at most
$10^{-6}K_a m^{2/p}/E^2$. For ordinary blocks this follows by induction
from $19(0.49861348)^2+55(0.50326312)^2<19$. For the other rows check
\[
 10^6(W_A-W_B)^2+19(u_1^2+u_2^2)
  +\max\left\{27\sum_{i=3}^6u_i^2,K_{\text{type of B}}u_7^2\right\}<K_a .
\]
Summing over the prefixes gives $U\le 10^{-6}\cdot19(1-r)/(1+r)<10^{-5}$.

\grouphead{The deterministic rule.}
Set $\Psi(Y,U)=0.0008\exp(2400Y-2400^2 U/8)$.
Choose the larger of the two scores
\[
             \omega\eta_I-\Psi(Y+y_I,U+\ell^2)
\]
with ties going to A. The weighted mean of the two proposed values of
$\Psi$ is at most the current $\Psi$. Indeed
$\log(g e^{\lambda y_A}+h e^{\lambda y_B})$ and its first derivative vanish at
zero. Its second derivative is a variance on two points at distance
$\ell$, at most $\ell^2/4$. Integrate twice up to $\lambda=2400$.
Consequently $\mathcal L\ge\Psi(Y,U)-0.0008$ throughout.

\begin{proof}[Conclusion of Theorem~\ref{th:sharp}]
The tree is finite regardless of choices. At completion \eqref{eq:path}
gives $\mathcal L\le1$. If $Y\ge 0.006$ then $\Psi\ge 0.0008 e^{7.2}>1.0008$,
a contradiction. Hence $n\le6+1.006c_0 E=T$. Pad with zero steps.
By \eqref{eq:wt} and \eqref{eq:path}, the gap in normalized units is at most
\[
 \frac{1.0008}{2\cdot2.3689\,E^p}\ \le\
 \frac{1.0008}{2\cdot2.3689}\left(\frac{1.006c_0\cdot20000}{19994}\right)^p
 T^{-p}<\frac29 T^{-p}.
\]
The exponential test uses the first 20 Taylor terms. The final comparison
uses 40th powers. Scaling back proves the claim.
\end{proof}

\needspace{8\baselineskip}
\subsection{Implementation of the adaptive policy}\label{sec:execution}
Algorithm~\ref{alg:horizon} uses normalized coordinates as in Section~\ref{sec:elementary}.
Each call to \textsc{Block} (Algorithm~\ref{alg:recursive}) starts at the current, unqueried iterate and returns the index of its last observation. At each query store the polynomial in~\eqref{eq:poly} before taking the next step. A connector uses the gradient just observed and advances to an unqueried iterate. The variables $Y,U,\mathcal L$ are shared by all calls. Of these, only $Y$ and $U$ enter the decisions.

\begin{algorithm}[H]
\caption{Adaptive gradient descent for Theorem~\ref{th:sharp}}\label{alg:horizon}
\small
\begin{algorithmic}[1]
\Procedure{Solve}{$T,L,R,x_0$}
\If{$T\le 20000$}
  \State Execute the $T$ steps of $B_{T+1}$ from~\eqref{eq:fixed} and \Return $x_T$.
\EndIf
\State $r\gets5/16$, $c_0\gets1.034$, $E\gets(T-6)/(1.006c_0)$.
\State Set $M_j\gets((1-r)r^j E)^p$ for $j=0,1,\ldots$ through the first $N$ with $M_N<1$.
\State $W_N\gets4$. For $j=N-1,\ldots,0$ set $W_j\gets P(M_j,W_{j+1})$ and $t^{(j)}\gets\sqrt{W_{j+1}/W_j}$.
\State $(Y,U,\mathcal L)\gets(0,0,0)$ and $\omega\gets1$.
\For{$j=0,\ldots,N-1$}
  \State \Call{Block}{$M_j,\un,\varnothing,\omega$}. Take step $1+M_j t^{(j)}$ and set $\omega\gets\omega/(t^{(j)})^2$.
\EndFor
\State Query the current point, take step $3/2$ and query its endpoint. Pad with zero steps to $T$ updates and \Return $x_T$.
\EndProcedure
\end{algorithmic}
\end{algorithm}
\newpage
\begin{algorithm}[H]
\caption{Recursive block with mass $m$, type $a$, anchor $o$ and multiplier $\omega$}\label{alg:recursive}
\small
\begin{algorithmic}[1]
\Procedure{Block}{$m,a,o,\omega$}
\If{$m<10^5$}
  \State Use the least $n$ with $\underline S_n\ge m$ and take the internal steps of the exact-mass construction in Appendix~\ref{sec:mass}.
  \State Query its endpoint and \Return its index.
\EndIf
\If{$a=\un$}
  \State $a_0\gets5/12$, $b_0\gets7/17$. Set $o'\gets\Call{Block}{b_0m,\un,\varnothing,\omega}$.
  \State Take step $1+a_0 b_0m$ and \Return \Call{Block}{$a_0m,a_0,o',\omega/a_0^2$}.
\EndIf
\State Use the row for $a$ in Table~\ref{tab:parameters}. Set $t_e=t_{\rm start}+m-1$.
\State $k\gets(V+1)/2$, $b\gets1/k$, $J\gets2k-a$, $c\gets3/8$, $g\gets(1-a)/(k-a)$, $h\gets1-g$.
\State Obtain $z_0,\ldots,z_4$ and $(s_q,\mu_q)_{q=1}^4$ from Appendix~\ref{sec:branches}.
\State $i_1\gets\Call{Block}{(1-b)m,\un,\varnothing,\omega}$. Take step $1+m(b-1/V)$.
\State $i_2\gets\Call{Block}{(1/V-z_0)m,\un,\varnothing,\omega V^2}$.
\State Evaluate $H$ from $o,i_1,i_2$ by~\eqref{eq:H}. Set $\eta_A\gets-(h/g)H$ and $\eta_B\gets H$.
\State Compute $W_A,W_B$ from Tables~\ref{tab:parameters} and~\ref{tab:mass}. Set $\bar W\gets gW_A+hW_B$.
\State $y_I\gets(m^{1/p}/E)(W_I-\bar W)$ for $I=A,B$ and $\ell\gets |y_A-y_B|$.
\State With $\Psi(Y,U)=0.0008\exp(2400Y-720000U)$, select $I\in\{A,B\}$ maximizing
\Statex \hspace{\algorithmicindent}\hspace{\algorithmicindent} $\omega\eta_I-\Psi(Y+y_I,U+\ell^2)$, choosing A on equality.
\State $(Y,U,\mathcal L)\gets(Y+y_I,U+\ell^2,\mathcal L+\omega\eta_I)$.
\If{$I=B$}
  \State Take step $1+m(z_0-1/J)$. Let $a_B$ be the type of B in Table~\ref{tab:parameters}.
  \State \Return \Call{Block}{$m/J,a_B,i_1,\omega J^2$}.
\EndIf
\State $i\gets i_2$.
\For{$q=1,\ldots,4$}
  \State Take step $1+m(z_{q-1}-s_q)$ and set $i\gets\Call{Block}{(s_q-z_q)m,c,i,\omega\mu_q}$.
\EndFor
\State \Return $i$.
\EndProcedure
\end{algorithmic}
\end{algorithm}

\subsection{The first adaptive decision}\label{sec:firstdecision}
For $T>20\,000$, the largest anchored mass is $m=(5/12)M_0$, where $M_0=[(11/16)(T-6)/(1.006c_0)]^p$ is the first prefix mass. The anchored mass increases from $99\,995.645$ at $T=25\,102$ to $100\,000.725$ at $T=25\,103$, crossing the threshold for the first time. At $T=25\,102$ the schedule is fixed and uses $24\,803$ observations.

At $T=25\,103$, the first ordinary child uses $8\,486$ observations and the two common children use $3\,960$ and $767$. Thus $o=8485$, $i_1=12445$ and $i_2=13212$ with indices starting at zero. The policy evaluates~\eqref{eq:H} at $i_2$, before taking the connector to either continuation. Since $Y=U=0$ and $\omega=a_0^{-2}$, it selects A precisely when
\[
 H\le \frac{g}{\omega}\bigl[\Psi(y_B,\ell^2)-\Psi(y_A,\ell^2)\bigr]\approx 2.2682\cdot10^{-5}.
\]

Both choices occur in dimension one. Set $x_0=L=R=1$ and let $f_\delta(0)=0$ and $f'_\delta(x)=\min\{\max\{x,0\},\delta\}$.
\begin{itemize}
\item For $\delta=1/M_0$, the gradient remains constant through $i_2$. Substitution in~\eqref{eq:poly} gives $\pl_i(u,v)=\delta(u+v)-\delta^2uv$ throughout this part of the trajectory. Thus the polynomials coincide, giving $H=0$ and path A with $24\,739$ allocated observations.
\item For $\delta=1/(b_0 M_0)$, where $b_0=7/17$, we have $x_o=\delta$. The connector $h_o=1+a_0 b_0 M_0$ takes the iterate into the flat region $x<0$. Hence $P_{i_1}=P_{i_2}$ and~\eqref{eq:H} gives
\[
 H=(1-a_0^2)(h_o-1)^2\delta^2=(1-a_0^2)a_0^2\approx0.14347.
\]
The policy takes path B with $24\,794$ allocated observations.
\end{itemize}
In both cases the later prefixes and terminal pair use $7\,749$ observations. Path A uses another $86+289+918+2484=3777$ observations and path B uses $3832$. All counts exclude zero padding.

%% file: proofs/randomization.tex
\needspace{14\baselineskip}
\section{Proof of Theorem~\ref{th:random}}\label{app:randomization}
\label{sec:random}
The same construction has an interpretation that uses no function
values at all. The objective and starting point are fixed independently
of the draw.

\grouphead{The distribution.}
For $T\le20000$ return the $T$ steps of $B_{T+1}$ in \eqref{eq:fixed} directly. Otherwise use the masses of
Section~\ref{sec:mass}. At each anchored decision draw a fresh independent uniform variate $\xi$ on $[0,1]$. Take A if $\xi<g$ for the current type and B otherwise.
Generate the scalar steps without evaluating the objective.
Discard the entire draw if its observation count exceeds $T$.
Repeat until accepted, then pad with zeros as in Section~\ref{sec:budget}.
Equivalently take the finite distribution conditioned on acceptance.

\begin{proof}[Proof of Theorem~\ref{th:random}]
First analyze the unconditioned experiment, in which any finite path
is completed. Normalize by $L$ and the actual initial distance to
$x^\star$, treating zero initial distance separately since all iterates
then stay at $x^\star$. The inequalities in \eqref{eq:path} hold pathwise
under arbitrary choices. Reveal the draws in the order in which the
deterministic policy would have made its decisions. At each decision,
the current observations on a fixed objective and the multiplier $\omega$
are determined by previous draws. The conditional mean of
$\omega\eta_I$ is zero. Hence $\E\mathcal L=0$ and
\[
      \E[f_e-f^\star]\le 1/(2W).
\]
The same calculation as for $\Psi$ in Section~\ref{sec:budget} gives
\[
      \E\exp(2400Y-720000U)\le1 .
\]
Both arguments are finite sums. One can add zero increments on paths
that end early. As $n>T$ implies $Y>0.006$ and $U<10^{-5}$ on every path,
\[
  \Pr(n>T)\le e^{-7.2}<1/1251.
\]
For a nonnegative loss, restriction to the accepted draws increases
its mean by a factor at most $1/\Pr(n\le T)<1251/1250=1.0008$.
Apply \eqref{eq:wt} and the last estimate in Section~\ref{sec:budget}.
The small horizons follow directly from the fixed construction.
\end{proof}

\grouphead{A simpler version.}
Already the small tables in Sections~\ref{sec:id}--\ref{sec:proof}
suffice for a separation in expectation. Use the same draws in an ordinary
block of mass $M=(T/5)^p$ for $T\ge5$. Conditionally on entry to each block, its expected $D_a$ is nonnegative. This holds at the leaves and follows inductively by \eqref{eq:enter} and Lemma~\ref{lem:two}, since the corrections cancel conditionally on the common prefix. Thus $\E C\ge0$ at the ordinary root.
The work calculation gives $\E n\le (5/2)M^{1/p}=T/2$.
Accept only draws with $n\le T$, which occur with probability at least
half. Equation~\eqref{eq:root} gives expected normalized gap at most
$1/M$ after conditioning. The smaller horizons allow all zero steps.

\grouphead{Order of play.}
The bound controls the worst fixed instance's expected gap.
The hard instance in a lower bound for each individual deterministic
schedule may depend on that schedule. In particular this result does
not give a single deterministic fixed schedule with the same bound.

%% file: proofs/radius.tex
\needspace{14\baselineskip}
\section{Proof of Theorem~\ref{th:relative}}\label{app:radius}
\subsection{Scaling the penalty by the initial gradient}\label{sec:scale}
We remove $R$ from the deterministic policy. Write $i_0$ for the starting observation of each procedure and keep $c_0=1.034$. Work in units $L=1$
without rescaling distances. Write $G$ for the squared gradient norm at
the start of the current procedure. If $G=0$, stop and pad the remaining
steps. Otherwise put $b=10^5$, and use
\[
 \Psi_A(Y,U)= A\exp(4000Y-2000000U)
\]
in the decision of Section~\ref{sec:budget}, resetting $Y,U,\mathcal L$
for each procedure. Exactly as before, at every decision
\begin{equation}\label{eq:self}
    \mathcal L\ge \Psi_A(Y,U)-A\ge -A.
\end{equation}
All coefficients use original distance units. The scalar $A$ comes
from the starting gradient and is specified separately below.

\grouphead{An ordinary block of mass $m\ge1$.}
Use the recursion and base case of Section~\ref{sec:proof}, with
$E=m^{1/p}$ in the definitions of $y_I,\ell$, and take $A=m^2 G/b^2$.
At the root $\mathcal L\le C$. Applying \eqref{eq:D} at the first shifted
observation $(y_{i_0},p_{i_0})$ and using
$p_e-p_{i_0}\ge\langle g_{i_0},y_e-y_{i_0}\rangle$ gives
\[
     \mathcal L\le C\le (1+m^2)G\le 2b^2 A .
\]
Now $U\le 19\cdot10^{-6}$ by Section~\ref{sec:budget}. If $Y\ge 0.016$
the exponent in \eqref{eq:self} is at least $26$ and $e^{26}>7b^2$,
a contradiction. The same allocation argument, with the smaller
base case and allowance $5/2$ from Section~\ref{sec:proof}, gives
\begin{equation}\label{eq:warm}
 n\le (5/2)m^{1/p}(1+Y)\le 2.54\,m^{1/p},\qquad
 C\ge -m^2G/b^2 .
\end{equation}

\grouphead{The terminal procedure.}
Use the prefixes of Section~\ref{sec:mass} at any $E\ge19000$.
Set $A=W^2G/b^2$. We claim $\mathcal L\le 6W^2G$. Let $W_i$ be the
terminal weight remaining at prefix $i$. Use the local notation $\xi_i=\sqrt{W_{i+1}/W_i}$,
and $\beta_i=W/W_i$. Start the comparator at $(v_0,w_0)=(y_{i_0},p_{i_0})$.
At the end of prefix $i$, write $(\widehat y_i,\pi_i,\widehat g_i)$ for its shifted point, shifted value and gradient. Set
\[
 (v_{i+1},w_{i+1})=\xi_i(v_i,w_i)+(1-\xi_i)(\widehat y_i,\pi_i).
\]
These comparators are above all shifted supports of the trajectory.
Write $X_i$ for the starting point of prefix $i$ and $C_i$ for its
signed quantity. Equation~\eqref{eq:D} and the support inequality
at $\widehat y_i$ give
\begin{equation}\label{eq:trans}
 \beta_{i+1}\|X_{i+1}-v_{i+1}\|^2+\beta_i C_i+2W(w_{i+1}-w_i)
 \le\beta_i\|X_i-v_i\|^2 .
\end{equation}
Indeed, $X_{i+1}-v_{i+1}=\xi_i(\widehat y_i-v_i-M_i \widehat g_i)$ and
$W(1-\xi_i)=2\beta_i M_i$. Sum \eqref{eq:trans} up to but excluding $i$,
then apply \eqref{eq:D} at $i$ itself. This gives
\begin{equation}\label{eq:partial}
 \beta_i\|\widehat y_i-v_i\|^2+\mathcal L_{\le i}
       +W(w_{i+1}+w_i-2w_0)\le G ,
\end{equation}
where $\mathcal L_{\le i}\le\sum_{j\le i}\beta_j C_j$ denotes the
running correction through the end of that prefix.

\subsection{Uniform error and observation bounds}\label{sec:relative}
Let $D=\max_i\sqrt{\beta_i}\|\widehat y_i-v_i\|$ over all the ordinary prefixes.
The increments defining $v_i$ give
\[
 \|v_i-v_0\|\le D\sum_{j<i}\frac{1-\xi_j}{\sqrt{\beta_j}}\le D
\]
since $\xi_j/\sqrt{\beta_j}=1/\sqrt{\beta_{j+1}}$. Thus $w_i-w_0\ge -\sqrt G\,D$ by the initial support.
From \eqref{eq:partial} and \eqref{eq:self},
\[
 D^2\le G+A+2W\sqrt G\,D,\qquad D\le (5/2)W\sqrt G .
\]
Indeed $D/(W\sqrt G)\le 1+\sqrt{1+W^{-2}+b^{-2}}<5/2$ by \eqref{eq:wt} and $E\ge19000$.
Apply \eqref{eq:partial} at the last prefix, after which there are no
choices. This proves $\mathcal L\le G+2W\sqrt G\,D\le 6b^2A$.
Now $U<10^{-5}$ and $Y\ge0.0115$ would again imply
$\Psi_A\ge A e^{26}$. Hence the terminal procedure satisfies
\begin{equation}\label{eq:end}
 n\le6+1.0115c_0 E,\qquad
 2W(f_e-f^\star)\le\|X_0-x^\star\|^2+(W/b)^2G .
\end{equation}

\begin{proof}[Proof of Theorem~\ref{th:relative}]
Use the fixed rule for $T\le20000$. Otherwise take $E=(T-7)/1.047$.
Compute the terminal weight $W$ before any query. Precede the terminal
procedure with the ordinary blocks of masses $W/b^j$ for $j\ge1$ with
$W/b^j\ge1$, in increasing order of mass. Prepend one observation of
mass one. Connect consecutive blocks, including the terminal procedure,
with a unit step, so the next start is the previous shifted endpoint.

For an ordinary block of mass $m$ starting at $X$, \eqref{eq:warm}
and \eqref{eq:D} give
\[
 \|y_e-x^\star\|^2+m^2G_e
 \le\|X-x^\star\|^2+(m/b)^2G .
\]
Here $p_e\ge f^\star$ by smoothness. The next squared gradient norm
is at most $G_e$ by cocoercivity. Thus $m^2G_e$ covers the added term
of the next block or of \eqref{eq:end}. For the first observation
there is no added term since $C=0$. Telescoping gives
$2W(f_e-f^\star)\le\|x_0-x^\star\|^2$.

We have $2.3689 E^p<W<3E^p$. Indeed
$\sqrt{P(M,B)}=(\sqrt B+\sqrt{B+8M})/2$ is 1-Lipschitz in $\sqrt B$.
Replacing the ideal last weight in \eqref{eq:wt} by $4$ adds at most
$2$ to the initial square root. Use $w<2.4$ and $E\ge19000$.
The count is at most
\[
 7+\left(1.0115c_0+\frac{2.54(3/b)^{1/p}}{1-b^{-1/p}}\right)E <7+1.047E=T.
\]
Pad with zeros. Since
$(1.047\cdot20000/19993)^p/(2\cdot2.3689)<0.224$, scaling $L$ back
proves the theorem. The file \texttt{budget\_check.py} verifies the constants.
\end{proof}

\needspace{17\baselineskip}
\section{Proof of Corollary~\ref{cor:strong}}\label{app:strong}
For condition number $\kappa=L/\mu$, use epochs of length
$\lceil\kappa^{40/51}\rceil$. Each reduces squared distance by a
factor at most $0.448$ since $\mu\|x-x^\star\|^2/2\le f(x)-f^\star$.
Theorem~\ref{th:random} gives the same conclusion in expectation with
factor $4/9$ using fresh independent draws at each epoch.

Iterating the contractions, conditioning on the start of each epoch in the random case, gives the stated relative squared-distance guarantee. For the deterministic predetermined comparison with $\kappa\ge2$, restart the Silver Stepsize Schedule with epoch length $O(\kappa^{1/s})$ to halve the squared distance. For the converse, \citet[Theorem~1.2]{jh} show that for $L>0$, $\kappa\ge\kappa_0>1$ and $0<\varepsilon<1$, any real list guaranteeing $\|x_T-x^\star\|^2\le\varepsilon\|x_0-x^\star\|^2$ for all starts and all $L$-smooth, $L/\kappa$-strongly convex objectives in every dimension satisfies
\[
 T\ge c(\kappa_0)\,\kappa^{1/s}\log(1/\varepsilon).
\]
Take $\kappa_0=2$. For a rule depending on $d$ and $x_0$, fix $d=T+1$ and $x_0=0$ as in Appendix~\ref{app:benchmark}. The reduction there preserves the squared-distance ratio. Adding $\mu\|z_\perp\|^2/2$ on the orthogonal complement preserves strong convexity and leaves the trajectory unchanged.

%% file: proofs/values.tex
\needspace{14\baselineskip}
\section{Proof of Theorem~\ref{th:values}}\label{app:values}
\label{sec:values} 
Write $s=\log_2(1+\sqrt2)$ and
$\Delta=p-s>0$. Request a value only when needed, always at a gradient query point.

In particular any $K=K(T)\to\infty$ suffices for $o(T^{-s})$ in normalized
units. For $K=\lceil T^\alpha\rceil$, $0\le\alpha\le1$, the guaranteed
power is $s+\alpha\Delta$. This is an upper bound on the error.

\grouphead{Discarding the interiors.}
Consider an ordinary prefix in Section~\ref{sec:mass}. Within that prefix
use local times and reset $\pl_{-1}=0$. Its recursion ends with fixed
leaves of mass below $10^5$, each having $C_i\ge0$. At leaf endpoints
only, replace the polynomial by
\[
              \widetilde{\pl}_i=\pl_i-\sum_{j\le i}C_j
\]
where $j$ runs over leaves. This replacement sets each leaf's signed
quantity to zero by \eqref{eq:eval}. It increases each comparison
$R_{ij}$ by the sum of the discarded quantities strictly after $i$
through $j$, preserving Lemma~\ref{lem:R}. It decreases the signed
quantity of the whole prefix. Thus every split, lower bound and decision
in Sections~\ref{sec:split}--\ref{sec:budget} works with these polynomials.
In \eqref{eq:path} the true prefix corrections dominate the new ones.

In fact the discarded quantities never need to be calculated.
Write $A_i=\widetilde{\pl}_i(t_i,t_i)$ for the current endpoint.
If the previous connector is $1+u$, the zero leaf quantity gives
\[
 A_i=A_{\rm prev}+2u p_{\rm prev}-u^2G_{\rm prev}+2m_i p_i+m_i^2G_i
\]
for a leaf of mass $m_i$. Omit the previous terms at the first leaf.
Thus only the endpoint value and squared gradient norm of each leaf are
used. Prefixes having no split and all fixed terminal blocks need no values.

\grouphead{Counting leaf endpoints.}
Group the leaves by their immediate parent. In a split of mass
$m\ge10^5$, sort the relative masses of the chosen children increasingly
and enclose them by $[\alpha_i,\beta_i]$ as in Section~\ref{sec:work}.
If the first $j>0$ children in this order are leaves, and all later
ones split, then $m\ge10^5/\beta_{j+1}$, with $\beta_{j+1}=1$ if all
are leaves. By the choice in \eqref{eq:pieces}, their total allocated
observation count is at least
\[
   \sum_{i=1}^j \min\{n:\underline S_n\ge 10^5\alpha_i/\beta_{j+1}\}
   \ \ge\ 1400 j.
\]
The file \texttt{value\_check.py} checks this for both ordinary cases
and all $4(6+3)$ anchored cases. The smallest average is at least $1417$.
Section~\ref{sec:budget} bounds the sum of the allocated counts, even
if some leaves finish early. This proves the first assertion.

\needspace{32\baselineskip}
\subsection{Scaling the construction to a prescribed value budget}\label{sec:lift}
\grouphead{Increasing all masses together.}
Work in normalized units. Take a power of two $N=2^k$ and put
$F=\rho^k=N^s$, where $\rho=1+\sqrt2$. Start from a construction with
an observation budget $H$. Multiply every ordinary prefix mass and
terminal weight by $F$. Every connector $1+u$ between blocks becomes
$1+Fu$. The following three facts make this possible.
\begin{enumerate}
\item A fixed ordinary leaf of mass $m$ and allocated count $n$ becomes
a leaf of mass $Fm$ with at most $Nn$ observations and $C\ge0$.
Join $N$ copies of the original fixed rule by $k$ balanced levels
of \eqref{eq:enter} at $a=\rho^{-1}$. Each level multiplies mass by
$\rho$. Only the last endpoint of the enlarged leaf needs a value.
\item The terminal singleton becomes an ordinary block of mass $F$
and $N$ observations with $C\ge0$. It has terminal weight $F$ by
\eqref{eq:D} since $F^2\ge F$. Every other terminal weight scales
as stated because $P(FM,FB)=F P(M,B)$ in \eqref{eq:terminal}.
\item For $H>20000$, plan the prefixes, splits and cutoff of
Sections~\ref{sec:mass}--\ref{sec:budget} in the original masses, using
$H$ in place of $T$. Use the enlarged masses for the endpoint records
and all signed quantities. The normalized coordinates, path multipliers,
$y_I$ and $\ell$ remain unchanged. Consequently the decision proof
bounds the original allocated count by $H$ and the actual observation
count by $NH$. The value count is at most $\lfloor H/1400\rfloor$.
The resulting gap is at most $2/(9 F H^p)$, since $W$ was multiplied by $F$.
\end{enumerate}
For $2\le H\le20000$ use the fixed terminal rule $B_H$, with $H$
observations and $H-1$ updates before enlargement. This gives
$2/(9 F (H-1)^p)$ and requires no values.

\begin{proof}[Conclusion of Theorem~\ref{th:values}]
If $T\le20000$ or $T\le1400K$, use the first assertion, with no
values for $T\le20000$. Otherwise choose the smallest power of two
$N$ for which
\[
 H=\lfloor T/N\rfloor\le \max(20000,1400 K).
\]
Since $N>1$, minimality gives $H\ge10000$ and $H\ge700K$.
For $H>20000$ we have $H\le1400K$ and thus use at most $K$ values.
The enlarged construction always fits in $NH\le T$ observations.
Pad with zero steps. Its loss is at most $2/(9N^s(H-1)^p)$.

To verify the coefficient use $T<N(H+1)$ and
\[
 \frac{T^s(512K)^\Delta}{N^s(H-1)^p}
 \le \left(\frac{10001}{9999}\right)^p
     \left(\frac{512}{700}\right)^\Delta <1 .
\]
Indeed $(700/512)^4>2$, whereas
$(10001/9999)^{4p}<2^p/\rho=2^\Delta$. The latter follows on taking
40th powers and using $\rho<2.4143$. Restore $LR^2$.
\end{proof}

All updates in this argument are scalar steps at the current iterate.
Only the number of times the policy consults the objective value has
changed. No other function values need to be returned.

%% file: main.bbl
\begin{thebibliography}{99}
\bibitem[Altschuler and Parrilo(2025a)]{ap1}
Altschuler, J.~M., and Parrilo, P.~A. (2025a).
\href{https://doi.org/10.1145/3708502}{Acceleration by stepsize hedging: Multi-step descent and the Silver Stepsize Schedule}.
\emph{Journal of the ACM}, 72(2), Article~12, 1--38.

\bibitem[Altschuler and Parrilo(2025b)]{ap2}
Altschuler, J.~M., and Parrilo, P.~A. (2025b).
\href{https://doi.org/10.1007/s10107-024-02164-2}{Acceleration by stepsize hedging: Silver Stepsize Schedule for smooth convex optimization}.
\emph{Mathematical Programming}, 213(1--2), 1105--1118.

\bibitem[Altschuler and Parrilo(in press)]{apr}
Altschuler, J.~M., and Parrilo, P.~A. (in press).
Acceleration by random stepsizes: Hedging, equalization, and the arcsine stepsize schedule.
\emph{Foundations of Computational Mathematics}.
\href{https://arxiv.org/abs/2412.05790v2}{arXiv:2412.05790v2}.

\bibitem[Barzilai and Borwein(1988)]{bb}
Barzilai, J., and Borwein, J.~M. (1988).
\href{https://doi.org/10.1093/imanum/8.1.141}{Two-point step size gradient methods}.
\emph{IMA Journal of Numerical Analysis}, 8(1), 141--148.

\bibitem[Drori and Teboulle(2014)]{dt}
Drori, Y., and Teboulle, M. (2014).
\href{https://doi.org/10.1007/s10107-013-0653-0}{Performance of first-order methods for smooth convex minimization: A novel approach}.
\emph{Mathematical Programming}, 145(1--2), 451--482.

\bibitem[Duchi et~al.(2011)Duchi, Hazan, and Singer]{duchi11}
Duchi, J., Hazan, E., and Singer, Y. (2011).
\href{https://jmlr.org/papers/v12/duchi11a.html}{Adaptive subgradient methods for online learning and stochastic optimization}.
\emph{Journal of Machine Learning Research}, 12(61), 2121--2159.

\bibitem[Grimmer(2024)]{grimmer23}
Grimmer, B. (2024).
\href{https://doi.org/10.1137/23M1588408}{Provably faster gradient descent via long steps}.
\emph{SIAM Journal on Optimization}, 34(3), 2588--2608.

\bibitem[Grimmer et~al.(2023)Grimmer, Shu, and Wang]{gswlong}
Grimmer, B., Shu, K., and Wang, A.~L. (2023).
Accelerated gradient descent via long steps.
\href{https://arxiv.org/abs/2309.09961v2}{arXiv:2309.09961v2}.

\bibitem[Grimmer et~al.(2025)Grimmer, Shu, and Wang]{gswgap}
Grimmer, B., Shu, K., and Wang, A.~L. (2025).
\href{https://doi.org/10.1287/ijoo.2024.0057}{Accelerated objective gap and gradient norm convergence for gradient descent via long steps}.
\emph{INFORMS Journal on Optimization}, 7(2), 156--169.

\bibitem[Grimmer et~al.(in press)Grimmer, Shu, and Wang]{gsw}
Grimmer, B., Shu, K., and Wang, A.~L. (in press).
Composing optimized stepsize schedules for gradient descent.
\emph{Mathematics of Operations Research}.
\href{https://arxiv.org/abs/2410.16249v2}{arXiv:2410.16249v2}.

\bibitem[Jeong and Hong(2026)]{jh}
Jeong, Y., and Hong, Y. (2026).
Silver rate is sharp for gradient descent.
\href{https://arxiv.org/abs/2611.30100v2}{arXiv:2611.30100v2}.

\bibitem[Jung et~al.(2026)Jung, Cho, and Yun]{jcy}
Jung, M., Cho, H., and Yun, C. (2026).
Stronger lower bounds for (non-)anytime acceleration of gradient descent.
\href{https://arxiv.org/abs/2609.04032v2}{arXiv:2609.04032v2}.

\bibitem[Kingma and Ba(2015)]{adam}
Kingma, D.~P., and Ba, J. (2015).
\href{https://arxiv.org/abs/1412.6980}{Adam: A method for stochastic optimization}.
In \emph{3rd International Conference on Learning Representations (ICLR)}.

\bibitem[Ma and Chen(2026)]{mc}
Ma, J., and Chen, Y. (2026).
A lower bound for stepsize-based acceleration of gradient descent.
\href{https://arxiv.org/abs/2608.10418v1}{arXiv:2608.10418v1}.

\bibitem[Malitsky and Mishchenko(2020)]{mm}
Malitsky, Y., and Mishchenko, K. (2020).
\href{https://proceedings.mlr.press/v119/malitsky20a.html}{Adaptive gradient descent without descent}.
In \emph{Proceedings of the 37th International Conference on Machine Learning}, PMLR 119, 6702--6712.

\bibitem[Nesterov(1983)]{nesterov83}
Nesterov, Yu.~E. (1983).
\href{https://www.mathnet.ru/eng/dan46009}{A method of solving a convex programming problem with convergence rate $O(1/k^2)$}.
\emph{Doklady Akademii Nauk SSSR}, 269(3), 543--547.

\bibitem[Taylor et~al.(2017)Taylor, Hendrickx, and Glineur]{thg}
Taylor, A.~B., Hendrickx, J.~M., and Glineur, F. (2017).
\href{https://doi.org/10.1007/s10107-016-1009-3}{Smooth strongly convex interpolation and exact worst-case performance of first-order methods}.
\emph{Mathematical Programming}, 161(1--2), 307--345.

\bibitem[Ye and Liu(2026)]{yl}
Ye, Y., and Liu, K. (2026).
Silver rate is (almost) optimal for gradient descent.
\href{https://arxiv.org/abs/2609.09152v3}{arXiv:2609.09152v3}.

\bibitem[Zhang and Jiang(2026)]{zj}
Zhang, Z., and Jiang, R. (2026).
\href{https://doi.org/10.1137/25M173898X}{Accelerated gradient descent by concatenation of stepsize schedules}.
\emph{SIAM Journal on Optimization}, 36(2), 1182--1210.
\end{thebibliography}
